\pdfoutput=1
\documentclass[11pt]{article}

\usepackage[T1]{fontenc}
\usepackage[margin=1in]{geometry}
\usepackage{amsmath,amssymb,amsthm}
\usepackage{booktabs,longtable}
\usepackage{microtype}
\usepackage[hidelinks]{hyperref}

\newcommand{\obsle}{\sqsubseteq}
\newcommand{\obslt}{\sqsubset}
\newcommand{\pair}[2]{\langle #1, #2 \rangle}
\newcommand{\D}{\mathcal{D}}                     
\newcommand{\Dhat}{\widehat{\mathcal{D}}}        
\newcommand{\emb}[1]{\iota(#1)}                  
\newcommand{\den}[1]{[\![#1]\!]}
\newcommand{\comb}[1]{\mathbf{#1}}
\newcommand{\I}{\comb{I}}
\newcommand{\K}{\comb{K}}
\newcommand{\Sc}{\comb{S}}
\newcommand{\J}{\comb{J}}
\newcommand{\B}{\comb{B}}
\newcommand{\Y}{\comb{Y}}
\newcommand{\Fc}{\comb{F}}
\newcommand{\V}{\comb{V}}
\newcommand{\A}{\comb{A}}
\newcommand{\Afp}{\A_{\mathrm{fp}}}               

\newcommand{\ty}[1]{\mathsf{#1}}
\newcommand{\Div}{\ty{Div}}
\newcommand{\lean}[1]{\texttt{\detokenize{#1}}}

\newcommand{\amb}[1]{\mathsf{#1}^{\sqcup}}       

\numberwithin{equation}{section}   

\newtheorem{theorem}{Theorem}
\newtheorem{proposition}[theorem]{Proposition}

\newtheorem{corollary}[theorem]{Corollary}

\theoremstyle{definition}

\newtheorem{example}[theorem]{Example}
\theoremstyle{remark}
\newtheorem{remark}[theorem]{Remark}

\title{Types from nondeterminism}
\author{Fritz Obermeyer}
\date{}

\begin{document}
\maketitle

\begin{abstract}
We uncover a rich type system already present within nondeterministic
combinatory algebra, the untyped language $T ::= \Sc \mid \K \mid \J \mid
(T\,T)$ modulo observational equivalence.
In Scott's framework of types as closures (increasing idempotents), we find
a programmable type-generating combinator $\A =
\bigsqcup\,\{\pair{r}{s} \mid r\circ s \obsle \I\}$ that maps every universally
quantified simple type (including booleans, sums, products, and Church numerals)
to a closure with the expected inhabitants.
Together with Scott's universal closure $\V$, the closure framework then
supplies function spaces, intersections, exact types, recursive types, and
dependent products.
The combinator $\A$ admits a two-line recursive definition, a unique
characterization by three universal Horn clauses, forward-chaining equational
inference, and direct operational reduction.
\end{abstract}

\section{Introduction}\label{sec:intro}

Recent work has explored training neural models of code on synthetic
programs~\cite{graumoya2024universal,bloem2025universal,cowsik2026selfplay}. An
ideal programming language for synthetic training data should have a minimal
grammar, be homoiconic (programs, data, and types share one representation),
admit rich equivalences so subterms generalize across contexts, and support
strong type abstraction. One tension is that untyped languages have simpler
grammars whereas typed languages enforce stronger abstraction. We resolve this
tension with a language that has an untyped grammar, $T ::= \Sc \mid \K \mid \J
\mid (T\,T)$, taken modulo observational equivalence
(Section~\ref{sec:calculus}), yet carries a rich and natural type system,
requiring no primitive data, tags, or typing rules.

We start with Sch\"onfinkel's century-old combinatory
algebra~\cite{schonfinkel1924bausteine} ($\Sc$ and $\K$), where two
obstructions arise: the range property prevents any closed term from having a
finite range of more than one point, and the absence of parallelism breaks full
abstraction, leaving no greatest implementation of OR (Section~\ref{sec:por}).
Following Plotkin~\cite{plotkin1977lcf}, we add a parallel operator, here an
untyped binary join $\J$. Join supplies parallel-or (closing Plotkin's gap at
simple types) and cures the range pathology,
yielding a two-valued term $\Div$ with range $\{\bot,\top\}$ and a three-valued
term $\ty{Semi}$ with range $\{\bot,\I,\top\}$. Generalizing $\ty{Semi}$ leads
to the central object of the paper (Section~\ref{sec:A}), the combinator
\[
  \A \;=\; \bigsqcup\,\{\pair{r}{s} \mid r\circ s \obsle \I\},
\]
the supremum over all pairs whose composite lies below the identity.
Although the index set $\{r\circ s\obsle\I\}$ is not even semidecidable, $\A$
is definable by a short recursive term and uniquely pinned down by three
universal Horn clauses, which drive both equational inference and direct
operational execution.

Building on Scott's 50-year-old framework of types as
closures~\cite{scott1976data}, $\A$ uniformly yields every finite polynomial
type as a closure, and quantifying type variables with $\A$ gives prenex
polymorphism whose inhabitants are determined by finite typed terms, including
a type of Church numerals. Together with Scott's universal closure $\V$, the
framework then supplies function spaces, intersections, exact types, recursive
types, and dependent products, all as ordinary terms of the untyped language
(Section~\ref{sec:closures}). Because every closure is inhabited by
$\top$, read as error, types here do not serve as propositions; propositions
are instead represented by tests valued in $\ty{Semi}$
(Section~\ref{sec:inhabited}). All stated theorems have been checked by the
kernel of Lean~4~\cite{demoura2021lean}.\footnote{The development, with a map
from statements to declarations, is at
\url{https://github.com/fritzo/hstar-lean}. See Appendix~\ref{app:lean}.}

\section{Syntax and observational semantics}\label{sec:calculus}

\paragraph{Terms and observations.}
We work in the untyped $\lambda$-calculus extended with a binary join $\sqcup$:
$M,N ::= x \mid \lambda x.M \mid M\,N \mid M\sqcup N$. Computation proceeds by
$\beta$-reduction together with nondeterministic branching, $M\sqcup N\to M$
and $M\sqcup N\to N$; a closed term \emph{converges} when some reduction path
reaches a head normal form. Every closed term is an applicative combination of
\[
  \Sc\,f\,g\,x = f\,x\,(g\,x),\qquad \K\,x\,y = x,\qquad \J\,x\,y = x\sqcup y,
\]
and the mechanization works directly with this combinatory presentation. The
\emph{observational preorder} is $M\obsle N$ iff for every context $C$,
convergence of $C[M]$ implies convergence of $C[N]$, and $\D$ is the quotient
of closed terms by the induced observational equivalence. This is the extension
to join of the maximal sensible theory
$\mathcal{H}^*$~\cite{hyland1976syntactic,wadsworth1976relation,barendregt1984lambda,deliguoro1995nondeterministic}.
In $\D$, join is associative, commutative, and idempotent, and application
distributes over joins in the function position:
\begin{equation}\label{eq:joinfun}
  (M\sqcup N)\,P \;=\; M\,P\sqcup N\,P .
\end{equation}

$\D$ is an extensional partial order (so $(\eta)$ holds) with least element
$\bot$ (any unsolvable term), greatest element $\top = \Y\,\K$,\footnote{Here
$\Y = \lambda f.\,(\lambda x.\,f\,(x\,x))\,(\lambda x.\,f\,(x\,x))$ is Curry's
fixed-point combinator.} and binary joins given by $\J$. A context lemma holds:
applicative contexts suffice, so $b\obsle c$ iff for every finite list $\vec x$
of closed terms, convergence of $b\,\vec x$ implies convergence of $c\,\vec x$.
Moreover, convergence is witnessed finitely: whenever $b\,\vec x$ converges,
some \emph{finite} Böhm-tree approximant of $b$ already converges on finite
approximants of $\vec x$. Application is monotone in both arguments, so
\begin{equation}\label{eq:subadd}
  f\,x \sqcup f\,y \;\obsle\; f\,(x\sqcup y),
\end{equation}
and, in contrast to \eqref{eq:joinfun}, the inequality is in general strict: a
function may inspect both branches of a joined argument. This failure of
additivity is the main technical obstacle of the paper. Because of it, an
observation of $\A\,g$ must be traced to a \emph{single} pair $(r,s)$ with
$r\circ s\obsle\I$, rather than assembled from components drawn from several.

\paragraph{The completed order.}
$\D$ has binary joins but not arbitrary infinite suprema, so to speak of
infinite joins like $\A$ before proving them definable we pass to its
join-completion $\Dhat$. For $b\in\D$, let $\mathrm{tr}(b)$ be the set of
closed argument lists $\vec x$ on which $b\,\vec x$ converges; by the context
lemma, $b\obsle c$ iff $\mathrm{tr}(b)\subseteq\mathrm{tr}(c)$. Taking $\Dhat$
to be all unions of sets $\mathrm{tr}(b)$, ordered by inclusion, yields a
complete lattice whose suprema are unions. The map $\emb{b}=\mathrm{tr}(b)$
embeds $\D\hookrightarrow\Dhat$, preserves binary joins, has join-dense image,
and preserves fixed-point iterations:
\begin{equation}\label{eq:fix}
  \emb{\Y f} \;=\; \textstyle\bigsqcup_n \emb{f^n\,\bot}.
\end{equation}
Application extends to $\Dhat$ by $F\,X = \bigsqcup\,\{\emb{f\,x} \mid
\emb{f}\obsle F,\ \emb{x}\obsle X\}$, and composition and Church pairing
$\pair{r}{s}=\lambda f.\,f\,r\,s$ extend via the embedded combinators. Because
$\D$ is join-dense in $\Dhat$, the supremum defining $\A$ takes the same value
whether $r,s$ range over $\D$ or $\Dhat$; we range over $\D$ below.

\paragraph{Types as closures.}
Following Scott~\cite{scott1976data}, a \emph{type} is a closure $a\in\D$: an
increasing idempotent, $\I\obsle a$ and $a\circ a = a$. We say $x$
\emph{inhabits} $a$, and write $x:a$, when $a\,x = x$. The inhabitants of a
closure form a lattice in the observational order, and $\top$ is always among
them. We read $\top$ as \emph{error} and $\bot$ as \emph{undefined}. A closure
can only increase its argument, and the types yielded below raise any rejected
argument to $\top$. Closures are closed under the function-space arrow
\begin{equation}\label{eq:arrow}
  s\to t \;=\; \lambda f, x.\ t\,(f\,(s\,x)),
\end{equation}
which is Scott's $s\rightsquigarrow t = \lambda u.\,t\circ u\circ s$
\cite[Thm.~5.3]{scott1976data}.

\section{Safety from nondeterminism}\label{sec:por}

In a pure untyped calculus ($\Sc$ and $\K$), every argument is untrusted code
and inspecting an argument means executing it. By the range property, any
function that inspects its input at all can be driven by a hostile caller to
infinitely many distinct outputs. Worse, different implementations can be
exploited in different ways, so even boolean OR fractures into endlessly many
inequivalent terms that agree on the two booleans while leaking arbitrary
behavior elsewhere. Static type systems treat this pathology by restricting
term formation in the syntax. Adding a single binary join $\J$ cures it without
restricting syntax at all: it supplies parallel-or, raises ill-formed inputs to
$\top$, and yields finite types directly inside the untyped calculus.

The standard Church booleans are $\K=\lambda x,y.\,x$ and $\Fc=\K\,\I=\lambda
x,y.\,y$. Then OR can be implemented by either $\lambda x, y.\,x\,\K\,y$ or
$\lambda x, y.\,y\,\K\,x$. One inspects $x$ first and diverges at $(\bot,\K)$;
the other inspects $y$ first and diverges at $(\K,\bot)$.

\begin{proposition}[No greatest pure OR]\label{prop:pure-or}
No term built from $\Sc$ and $\K$ that computes OR on $\K$ and $\Fc$ lies above
both $\lambda x, y.\,x\,\K\,y$ and $\lambda x, y.\,y\,\K\,x$.
\end{proposition}

Such a term would diverge at $(\bot,\bot)$ and converge at $(\bot,\K)$ and
$(\K,\bot)$. A pure term that diverges at $(\bot,\bot)$ is strict in one fixed
argument, because its head reduction is deterministic.

Plotkin, and independently Sazonov~\cite{sazonov1976expressibility}, found the
same gap in PCF, and parallel-or is Plotkin's witness. Two PCF
terms are operationally equivalent, yet the standard model separates them by
applying them to parallel-or~\cite[\S4, Table~1]{plotkin1977lcf}. He extends
PCF with parallel conditionals, which define parallel-or, and the model becomes
fully abstract~\cite[Thm.~4.3]{plotkin1977lcf}. We add join instead.
Parallel-or is then the term
\begin{equation}\label{eq:por}
  \mathrm{por} \;=\; \lambda x, y.\ x\,\K\,y \,\sqcup\, y\,\K\,x ,
\end{equation}
whose values on $\bot,\K,\Fc$ are exactly those of Plotkin's Table~1.
Plotkin's parallelism excludes inconsistent results in parallel computations;
join admits them, as in $\K\sqcup\Fc$. Adding join suffices to define every computable element of Plotkin's standard
model of PCF, including parallel-or (Appendix~\ref{app:plotkin}).

\paragraph{Curing the range pathology.}\label{sec:range}
Join cures the range pathology immediately. Define
\begin{equation}\label{eq:div}
  \Div \;=\; \lambda x.\ \Y\,(\lambda y.\ x\sqcup \K\,y),
  \qquad \Div\,x \;=\; \textstyle\bigsqcup_n \K^n\,x .
\end{equation}
If $x=\bot$, then $\K^n\,\bot=\bot$ for every $n$, so $\Div\,\bot=\bot$ by
\eqref{eq:fix}. If $x\neq\bot$, then $x$ converges; for any $n$ closed arguments
$\vec y$, the branch $\K^n\,x\,\vec y$ reduces to $x$ and therefore converges,
so $\Div\,x\,\vec y$ converges for every $\vec y$ and $\Div\,x=\top$. Thus
$\Div$ is the greatest strict function, a closure whose range is $\{\bot,\top\}$.

\begin{remark}[The range property]\label{rem:range}
Join is necessary for finite types. In the pure $\lambda$-calculus, and
likewise for pure $\Sc,\K$-terms in $\D$, the range of any closed non-constant
term is infinite~\cite[\S20.2]{barendregt1984lambda}. The proof is a Böhm-out
argument: any input inspection exposes a channel through which arbitrary
arguments can be tunneled to the output. Barendregt attributes the result for
theories of Böhm-tree equality to Wadsworth~\cite{barendregt2008range}, while
Polonsky showed that it fails for the smaller theory
$\mathcal{H}$~\cite{polonsky2012range}. Pure combinatory logic therefore cannot
collapse arbitrary inputs onto a finite domain; with join, $\Div$ already has a
two-point range (as in Scott's calculus, where union is
definable~\cite{scott1976data}).
\end{remark}

A third point lets a computation succeed and continue. Call a pair of terms
$(r,s)$ \emph{admissible} when $r\circ s\obsle\I$, with $r$ the
\emph{retraction} and $s$ the \emph{section}. Admissible pairs compose, since
$(r\circ r')\circ(s'\circ s)\obsle\I$, and every admissible retraction is
strict, since $r\,\bot\obsle r\,(s\,\bot)\obsle\bot$. Define in $\Dhat$
\begin{equation}\label{eq:semi}
  \ty{Semi}\,f \;=\; \bigsqcup\,\{r\circ f\circ s \mid r\circ s\obsle\I\},
\end{equation}
which sends $f$ to the join of its admissible conjugates. Its complete
description is
\begin{equation}\label{eq:semicases}
  \ty{Semi}\,f \;=\;
  \begin{cases}
    \bot & \text{if } f = \bot,\\
    \I   & \text{if } \bot\neq f\obsle\I,\\
    \top & \text{otherwise.}
  \end{cases}
\end{equation}

The three cases of \eqref{eq:semicases} preview the proof rhythm of the paper.
\emph{Strictness} fixes $\bot$: every admissible retraction is strict, so
$\ty{Semi}\,\bot=\bot$.
\emph{Cancellation and shifting} fix $\I$: if $f\obsle\I$, then
$r\circ f\circ s\obsle r\circ s\obsle\I$ for every admissible pair; if also
$f\neq\bot$, then $f$ is a partial $\eta$-expansion of $\I$, and conjugating by
the shift pair $(\lambda u.\,u\,\top,\;\lambda x,y.\,x)$ (whose composite is
$\I$) peels off extra arguments until $r\circ f\circ s$ reaches $\I$.
\emph{Defect-bubbling} raises everything else to $\top$: if $f\not\obsle\I$,
some finite Böhm-tree approximant $b\obsle f$ disagrees with $\I$ at a finite
defect (a $\top$, a wrong head variable, or a wrong arity); tagging bound
variables with distinct arities exposes the mismatch and raises $\top$, and
shift conjugations bubble that $\top$ out to the root, forcing
$\ty{Semi}\,f=\top$. (For a non-strict $f$, the single pair $\pair{\Div}{\bot}$
already suffices: $\Div\circ\bot=\bot$, and $\Div\circ f\circ\bot =
\lambda x.\,\Div\,(f\,\bot) = \top$.)

Admissibility is weaker than the conditions usually imposed on such pairs. An
embedding-projection pair satisfies $r\circ s = \I$ together with a condition on
$s\circ r$, and a Galois connection has both a unit and a counit. Admissibility
is the single inequality $r\circ s\obsle\I$, admitting pairs such as
$\pair{\Div}{\bot}$ and $\pair{\bot}{\top}$ that are not embedding-projection
pairs.

Thus $\ty{Semi}$ is a closure with exactly three fixed points: $\bot$, $\I$,
and $\top$. The relation $f\obsle\I$ is undecidable, since $\Div\,f\obsle\I$
holds iff $f$ diverges, and convergence of closed terms is undecidable by the
Scott--Curry theorem~\cite{barendregt1984lambda}. Because \eqref{eq:semi} joins
over all admissible pairs, it is not yet evident that $\ty{Semi}$ is even a
term. Section~\ref{sec:A} shows that it is, as one instance of a single
combinator $\A$ that generates every polynomial and polymorphic type as well.

\section{The \texorpdfstring{$\A$}{A} combinator}\label{sec:A}

The supremum \eqref{eq:semi} is one instance of a single, programmable element
already present in $\D$. Define in $\Dhat$
\begin{equation}\label{eq:A}
  \A \;=\; \bigsqcup\,\{\pair{r}{s} \mid r\circ s \obsle \I\}
     \;=\; \lambda f.\,\bigsqcup\,\{f\,r\,s \mid r\circ s \obsle \I\}.
\end{equation}
Thus $\A\,\lambda r, s.\,M$ joins $M$ over all admissible pairs, unifying
$\ty{Semi} = \lambda f.\,\A\,\lambda r, s.\,r\circ f\circ s$ with every
polynomial and prenex polymorphic type below. Because a join of pairs is not a
pair of joins, $\A$ keeps the retraction $r$ and section $s$ coupled in each
instance. Although the index set $\{r\circ s\obsle\I\}$ is $\Pi^0_2$ (neither
decidable nor semidecidable), $\A$ is definable by a short recursion that
enumerates a complete basis of admissible pairs.

\subsection{Three equivalent descriptions}

Write $\B\,f\,g = f\circ g$, and consider the following universal Horn clauses
on an unknown $a\in\D$, for all $f,g,r,s\in\D$:
\begin{align}
  a\,\B &\obsle \I \tag{Comp}\label{horn:comp}\\
  a\,(\lambda r, s.\ g\,(f\,r\,s)) &\obsle g\,(a\,f) \tag{Nat}\label{horn:nat}\\
  r\circ s\obsle \I &\;\Longrightarrow\; \pair{r}{s}\obsle a. \tag{Pair}\label{horn:pair}
\end{align}
Composing the two components of $a$ gives nothing above the identity, $a$ may
be moved out of an argument, and $a$ lies above every admissible pair.

\begin{theorem}[Three equivalent descriptions]\label{thm:main}
Let $\Afp$ be the least fixed point
\begin{equation}\label{eq:Afp}
\begin{aligned}
  \Afp = \Y\,\lambda a.\ & \pair{\I}{\I}\\
  {}\sqcup{} & a\,\bigl(\lambda r, s.\ \pair{\lambda u.\ r\,(u\,\top)\,\K
      \sqcup a\,(\lambda r', s'.\ r\,(u\,(s'\,\bot))\,(\K\,r'))}{\lambda x, y.\ s\,\pair{x}{y}}\bigr),
\end{aligned}
\end{equation}
explained in Appendix~\ref{sec:small-a}. For every $a\in\D$ the following are equivalent:
\begin{enumerate}
\item[(a)] $\emb{a} = \bigsqcup\{\emb{\pair{r}{s}} \mid r\circ s\obsle\I\}$ in
  $\Dhat$;
\item[(b)] $a = \Afp$;
\item[(c)] $a$ satisfies \eqref{horn:comp}, \eqref{horn:nat}, and \eqref{horn:pair}.
\end{enumerate}
In particular the supremum \eqref{eq:A} is definable, and
\eqref{horn:comp}, \eqref{horn:nat}, and \eqref{horn:pair} have exactly one solution in $\D$.
\end{theorem}

In \eqref{eq:Afp}, the second branch \emph{widens} a pair $(r,s)$ to a pair
$(r^+,s^+)$: the section $s^+\,x\,y = s\,\pair{x}{y}$ packs one additional
$\eta$-argument $y$ alongside $x$, while the retraction $r^+$ decodes $x$ by
feeding $\top$ for $y$ and simultaneously checks, using a fresh pair $(r',s')$
from $a$, that the $y$-slot merely forwards $y$. The equivalences of
Theorem~\ref{thm:main} follow in three steps (full proofs in
Appendix~\ref{sec:proofs}):
\begin{description}
\item[Soundness ($\emb{\Afp}\obsle\A$).] The seed $\pair{\I}{\I}$ is
  admissible, and widening preserves admissibility: if $\emb{a}\obsle\A$ and
  $r\circ s\obsle\I$, then $r^+\,(s^+\,x)\obsle
  x\sqcup a\,(\lambda r',s'.\,r'\,(s'\,\bot)) = x$. Induction on finite
  unfoldings of $\Y$ gives $\emb{\Afp}\obsle\A$.
\item[Completeness ($\A\obsle\emb{\Afp}$).] The proof factors through the
  fresh-name reduction machine of Section~\ref{sec:reduction}
  (Appendix~\ref{sec:generic}). By induction on reduction length, any
  convergent observation of an admissible instance $f\,r\,s\,\vec x$ is
  dominated by a single run with a fresh generic pair. Conversely, any finite
  generic run uses bounded $\eta$-arity $n$ and is replayed by the $n$-fold
  widened pair $(r_n,s_n)$ below $\Afp$.
\item[Horn characterization.] Clause \eqref{horn:pair} gives $\A\obsle a$.
  Conversely, for any $a$ satisfying the clauses, \eqref{horn:nat} forces $a$
  to behave as a join of pairs and \eqref{horn:comp} bounds
  $a\obsle\pair{\top}{\top}$; finite Böhm approximation then reduces every
  observation of $a$ to a concrete pair $\pair{r}{s}\obsle a$, which is
  admissible by \eqref{horn:comp}.
\end{description}
Henceforth we write $\A$ for the common value, an element of $\D$.

In applications the theorem is used through the following rule. For every
$f$, every list of arguments $\vec x$, and every $z$,
\begin{equation}\label{eq:head}
  \A\,f\,\vec x \obsle z \quad\iff\quad
  \text{for all } r,s:\ \ r\circ s\obsle\I \;\Rightarrow\; f\,r\,s\,\vec x\obsle z .
\end{equation}
This \emph{head rule} says that $\A\,f\,\vec x$ is the least upper bound of
its instances, in $\D$ itself, at every arity. Consequently every
observation of $\A\,f\,\vec x$ is an observation of a single admissible
instance. The three Horn clauses \eqref{horn:comp}, \eqref{horn:nat}, and
\eqref{horn:pair} are independent: $\pair{\Div}{\top}$ fails only
\eqref{horn:comp}, $\bot$ fails only \eqref{horn:pair}, and the Lean
development constructs a term failing only \eqref{horn:nat}.

Starting from $(r_0,s_0)=(\I,\I)$ and iterating the widening step
$(r,s)\mapsto(r^+,s^+)$ of \eqref{eq:Afp} with $a=\A$ yields a countable family
$(r_n,s_n)$ whose sections pack $n$ arguments into nested pairs,
$s_n\,x\,y_1\ldots y_n = \pair{\ldots\pair{\pair{x}{y_1}}{y_2}\ldots}{y_n}$.

\begin{corollary}[Basis]\label{cor:basis}
Each pair $(r_n,s_n)$ is admissible, and
$\emb{\A} = \bigsqcup_n \emb{\pair{r_n}{s_n}}$ in $\Dhat$. Hence
$\A\,f\,\vec x\obsle z$ if and only if $f\,r_n\,s_n\,\vec x\obsle z$ for
every $n$.
\end{corollary}

This replaces the $\Pi^0_2$ index set of \eqref{eq:A} by an effectively
generated family: each observation of $\A$ is an observation of a single
$\pair{r_n}{s_n}$, so one wrapping discipline of each width serves every
admissible pair.

Section~\ref{sec:laws} turns the Horn characterization into a forward-chaining
equational system, and Section~\ref{sec:reduction} gives a direct operational
semantics for $\A$ using fresh names.

\subsection{Reasoning with \texorpdfstring{$\A$}{A}}\label{sec:laws}

The Horn characterization and head rule \eqref{eq:head} turn $\A$ into a
forward-chaining equational theory, well suited to deductive saturation (as in
Datalog or equality saturation). In $\A\,\lambda r, s.\,M$, the variables $r$
and $s$ range jointly over admissible pairs, and computations proceed by the
following rewrite and introduction rules:
\begin{align}
  \A\,\lambda r, s.\,m &= m \qquad (r,s \text{ not free in } m)
     \label{eq:const}\\
  \A\,\lambda r, s.\,r\circ s &= \I \label{eq:AB}\\
  \A\,\lambda r, s.\,f\,(r\circ s) &= f\,\I \label{eq:fusion}\\
  (\A\,\lambda r, s.\,M)\,x &= \A\,\lambda r, s.\,M\,x \label{eq:app}\\
  \A\,\lambda r, s.\,(M\sqcup N) &= (\A\,\lambda r, s.\,M)\sqcup(\A\,\lambda r, s.\,N) \label{eq:sup}\\
  g\,(\A\,\lambda r, s.\,M) &= \A\,\lambda r, s.\,g\,M \qquad (g \text{ preserves joins})
     \label{eq:out}\\
  \A\,\lambda r, s.\,\pair{r}{s} &= \A \label{eq:eta}
\end{align}
Two specializations are immediate from the admissible pairs $\pair{\Div}{\bot}$
and $\pair{\bot}{\top}$: $\A\,\K = \Div$ (the greatest admissible retraction)
and $\A\,\lambda r, s.\,f\,(s\circ r) = f\,\top$.

\paragraph{Eliminating $\A$ by fusion.}
Law \eqref{eq:fusion} is the workhorse of equational computation with $\A$.
Reading $s$ as wrapping a value and $r$ as unwrapping it, wrapping followed
immediately by unwrapping cancels under $\A$ and eliminates the binder. It is a
short-cut fusion law in the sense of deforestation~\cite{gill1993short}.

\paragraph{Type checking by Horn premises.}
To prove an inhabitation judgment $x : \A\,g$ (that is, $\A\,g\,x = x$), it
suffices by the head rule \eqref{eq:head} to verify $g\,\I\,\I\,x = x$ and the
Horn premise
\begin{equation}\label{eq:check}
  r\circ s\obsle\I \;\Longrightarrow\; g\,r\,s\,x\obsle x .
\end{equation}
For example, $\I : \ty{Semi}$ follows in one step from
$r\circ\I\circ s = r\circ s \obsle \I$, and every constructor typing rule for
the types in Section~\ref{sec:types} is checked in the same way. Rules of this
shape form a forward-chaining equational theory of types suitable for
saturation.

\paragraph{Generating new admissible pairs.}
Admissible pairs are closed under composition and under the widening step
$(r,s)\mapsto(r^+,s^+)$ of \eqref{eq:Afp} taken with $a=\A$:
\begin{equation}\label{eq:widen}
  \A\,\lambda r, s.\,M[r^+/r,\,s^+/s] \;\obsle\; \A\,\lambda r, s.\,M .
\end{equation}
Together with $\pair{\I}{\I}$, widening generates the countable basis of
Corollary~\ref{cor:basis}.

\paragraph{Boundaries of equational reasoning.}
Two plausible rules fail. First, $\A$ does not move into an arbitrary argument:
only the inequality \eqref{horn:nat} holds for general $g$, because application
is not additive in its argument \eqref{eq:subadd}. Second, $\A$ cannot be
duplicated:
\begin{equation}\label{eq:share}
  \A\,\lambda r, s.\,\pair{\pair{r}{s}}{\pair{r}{s}} \;\obslt\; \pair{\A}{\A}.
\end{equation}
The left side shares one pair across both components, whereas the right side
chooses the two pairs independently. Finally, not every callback yields a
closure (for example $\A\,\lambda r, s.\,\K = \K$ by \eqref{eq:const});
Section~\ref{sec:types} identifies the callbacks that do.

\subsection{Executing \texorpdfstring{$\A$}{A} with fresh names}\label{sec:reduction}

Equational reasoning saturates laws about $\A$; to \emph{execute} a program
containing $\A$ directly without expanding the recursive definition
\eqref{eq:Afp}, we treat $\A$ as a primitive constant in call-by-name head
reduction with three operational rules (formalized in
Appendix~\ref{sec:generic}):
\begin{enumerate}
\item \emph{Opening.} A head application $\A\,f\,\vec N$ allocates a fresh
  \emph{generic pair} of names $(r_i,s_i)$ and reduces to $f\,r_i\,s_i\,\vec N$.
  Copying an unopened $\A$ allocates independent pairs; occurrences of
  $(r_i,s_i)$ inside one opened call share the same wrapper, reflecting
  \eqref{eq:share}.
\item \emph{Wrapping.} The section $s_i$ is inert: any term headed by $s_i$ is a
  head normal form and converges.
\item \emph{Unwrapping.} To reduce $r_i\,M$, the machine reduces $M$ to a
  head normal form $\lambda z_1,\dots,z_n.\,h\,\vec N$. If
  $h\,\vec N = s_i\,N_0\,N_1\dots N_n$, it treats $M$ as an $\eta$-expansion of
  $s_i\,N_0$: it returns $N_0[\top/\vec z]$ joined, for each $j=1,\dots,n$,
  with a \emph{forwarding check}
  $\A\,\lambda r', s'.\,r'\,(N_j[s'\,\bot/z_j,\,\top/z_l]_{l\neq j})$
  that reduces to $\bot$ when $N_j$ merely forwards $z_j$ ($N_j\obsle z_j$) and
  raises $\top$ otherwise. On any other head (a bound variable, another pair's
  section, a retraction, or a wrong arity), $r_i\,M$ raises $\top$.
\end{enumerate}

In this machine, $\ty{Semi}\,\I\,x$ reduces to $r\,(s\,x)$ and returns $x$;
$\ty{Semi}\,(\lambda x, y.\,x\,y)\,x$ reduces to $r\,(\lambda y.\,s\,x\,y)$,
passes the forwarding check on $y$, and returns $x$; whereas
$\ty{Semi}\,\K\,x$ reduces to $r\,(\lambda b.\,s\,x)$, which has an abstraction
with no matching argument, and raises $\top$. No concrete pair is ever guessed.

This operational semantics is adequate and exact: a closed program built from
$\Sc$, $\K$, $\J$, and $\A$ converges under these rules if and only if it
converges with $\Afp$ in place of $\A$, and the extended calculus is
conservative over $\D$ (Theorem~\ref{thm:generic} in
Appendix~\ref{sec:generic}). For any closed callback $f$ and arguments $\vec x$,
the machine semidecides whether an admissible instance $f\,r\,s\,\vec x$
converges. Once opened, the generic pair satisfies the Galois insertion
$r\,(s\,x)=x$ and $M\obsle_\nu s\,(r\,M)$ for all terms $x$ and $M$, open or
closed, in the extended observational order $\obsle_\nu$ over contexts that may
contain live names (Corollary~\ref{cor:galois}), even though the concrete
admissible pairs it stands for satisfy only $r\circ s\obsle\I$.

\subsection{Polynomial and polymorphic types}\label{sec:types}

\paragraph{Polynomial signatures.}
A finite \emph{signature} $\sigma = (n_1,\dots,n_m)$ lists the arities of
$m$ constructors. A value of $\sigma$, in the Church encoding, takes one
handler for each constructor and applies the handler of its own
constructor to its fields. Write
$\mathrm{post}_n\,s\,h = \lambda x_1,\dots,x_n.\ s\,(h\,x_1\dots x_n)$ and
define the generator and the type of $\sigma$ by
\begin{equation}\label{eq:gsigma}
  g_\sigma\,r\,s\,f\,h_1\dots h_m \;=\;
    r\,\bigl(f\,(\mathrm{post}_{n_1}\,s\,h_1)\dots(\mathrm{post}_{n_m}\,s\,h_m)\bigr),
  \qquad T_\sigma \;=\; \A\,g_\sigma .
\end{equation}
Thus $T_\sigma\,f$ wraps the answer of every handler with $s$, runs $f$,
unwraps the result with $r$, and joins over all admissible pairs. A value that
selects a handler and applies it to its fields does not inspect the wrapped
answer, and is fixed by fusion \eqref{eq:fusion}. A value that inspects the
answer is raised to $\top$ (Appendix~\ref{sec:proofs}). The fields themselves
are unconstrained and range over all of $\D$.

\begin{theorem}[Polynomial types]\label{thm:poly}
For every finite signature $\sigma$, $T_\sigma$ is a closure and preserves
binary joins:
\[
  \I\obsle T_\sigma,\qquad
  T_\sigma\circ T_\sigma = T_\sigma,\qquad
  T_\sigma\,(f\sqcup h) = T_\sigma\,f\sqcup T_\sigma\,h.
\]
\end{theorem}

The join over admissible pairs is already idempotent. The theorem is uniform in
$\sigma$, yielding $\Div = T_{()}$, $\ty{Semi} = T_{(0)}$,
$\amb{Bool} = T_{(0,0)}$, $\amb{Maybe} = T_{(0,1)}$, $\amb{Sum} = T_{(1,1)}$,
and $\amb{Prod} = T_{(2)}$ (collected in Table~\ref{tab:types} alongside their
exact counterparts). We write $\amb{T}$ for these additive polynomial types.
Being additive, each contains with any two of its elements their join: an
\emph{ambiguous} value, which may answer as either. Thus $\amb{Bool}$ has five
elements, the fifth being $\J = \K\sqcup\Fc$, strictly below $\top$.

If $x : T_\sigma$ and $x\neq\top$, then every context that succeeds on $x$
succeeds on a single finite join of constructor terms below $x$, even when the
context uses $x$ more than once (Appendix~\ref{sec:proofs}). Thus the elements
of a polynomial type are $\top$ and the suprema of joins of constructor terms.
For signatures without fields this gives an exact count.

\begin{theorem}[Finite types]\label{thm:count}
If $\sigma = (0,\dots,0)$ has $m$ constructors, the inhabitants of
$T_\sigma$ are exactly $\top$ and the joins of the $2^m$ sets of
constructors, the empty join being $\bot$: $2^m+1$ elements in all.
\end{theorem}

The cases $m = 0, 1, 2$ are $\Div$, $\ty{Semi}$, and $\amb{Bool}$, with
$2$, $3$, and $5$ elements.

\paragraph{Binding in both directions.}\label{sec:binding}
In a polynomial type the pair is used covariantly: handler answers are wrapped,
results unwrapped. Under an arrow, a type variable appears both positively and
negatively, and the two components of the pair exchange roles, acting as the
reify and reflect operations of normalization by evaluation. For a simple type
$\tau$ over one atom $\alpha$, define $(\alpha^+,\alpha^-) = (r,s)$ and
$(\tau_1\to\tau_2)^{\pm} = \tau_1^{\mp}\to\tau_2^{\pm}$ using the arrow
\eqref{eq:arrow}, and put
\begin{equation}\label{eq:hereditary}
  \forall\alpha.\,\tau \;=\; \A\,\lambda r, s.\ \tau^+ .
\end{equation}
For the Church numerals $\tau=(\alpha\to\alpha)\to\alpha\to\alpha$, this is
\[
  (\forall\alpha.\,\tau)\,f \;=\; \A\,\lambda r, s.\
    \lambda h, x.\ r\,\bigl(f\,(s\circ h\circ r)\,(s\,x)\bigr).
\]
Here $f$ receives a wrapped successor and a wrapped zero, and its result is
unwrapped; any Church numeral only iterates the first on the second and is fixed
by fusion \eqref{eq:fusion}.

\begin{proposition}\label{prop:hereditary}
$\forall\alpha.\,\tau$ is extensive, and $(\forall\alpha.\,\tau)\,M = M$ for
every closed simply typed term $M:\tau$, where typed terms may use $\bot$,
$\top$ and joins at every type. For the numerals it also fixes the infinite
numeral $\Y\,(\lambda n, h, x.\,h\,(n\,h\,x))\neq\bot$, and it raises the
ill-typed $\lambda h, x.\,x\,x$ to $\top$.
\end{proposition}

The proposition is a parametricity result: its proof uses a logical relation
that relates $x$ to $y$ at $\alpha$ when $x\obsle s\,y$ or $y=\top$; because
one section $s$ is shared throughout, monotonicity alone lets the relation
absorb joins.

The construction extends to simple types $\tau$ over type variables
$\alpha_1,\ldots,\alpha_n$ together with the unquantified atom $\I$, a
\emph{payload slot} whose pair is $(\I,\I)$. Nesting $n$ uses of $\A$
quantifies over the pairs for $\alpha_1,\ldots,\alpha_n$ independently, giving
a cast $\forall\alpha_1\ldots\alpha_n.\,\tau$. An occurrence of $\I$ is
\emph{positive} if it lies to the left of an even number of arrows. In this
general setting, polynomial types are the one-variable special case
$T_\sigma = \forall\alpha.\,(\I\to\dots\to\I\to\alpha)\to\dots\to\alpha$, and
Church lists $\forall\alpha.\,(\I\to\alpha\to\alpha)\to\alpha\to\alpha$ combine
a payload slot with arguments of variable type. Typed terms may use $\bot$,
$\top$, joins at every type, and any closed term at a payload slot.

\begin{theorem}[Prenex polymorphism and finite typed approximants]\label{thm:payload}
Let $\tau$ be a simple type over $\alpha_1,\ldots,\alpha_n$ and $\I$ in
which every occurrence of $\I$ is positive. Then
$\forall\alpha_1\ldots\alpha_n.\,\tau$ is a closure that preserves binary
joins. On every finite closed Böhm tree $b$, its value is the denotation
of an explicit finite typed $\eta$-long form at $\tau$, and
$f:\forall\alpha_1\ldots\alpha_n.\,\tau$ if and only if every context
that succeeds on $f$ succeeds on some finite term $t:\tau$ with
$t\obsle f$.
\end{theorem}

Theorem~\ref{thm:poly} is a special case. On a finite Böhm tree, the cast keeps
joins in arguments and below lambdas, replaces any subterm that fails an arity
or forwarding check by $\top$ in place, and keeps a payload together with its
own structure while substituting $\top$ for any bound variables free in it. For
example, at $((\alpha\to\alpha)\to\alpha)\to\alpha$ the cast of
$\lambda h.\,h\,(\lambda x, z.\,x)$ is $\lambda h.\,h\,\top$ (wrong arity for
$\alpha\to\alpha$), and at $\alpha\to\beta\to\alpha$ the cast sends
$\lambda x, y.\,y$ to $\top$ (wrong type variable). Without the positivity
condition on $\I$, $\forall\alpha_1\ldots\alpha_n.\,\tau$ is still a closure
preserving all finite joins, though its fixed points need not be covered by
typed terms (Theorem~\ref{thm:alltypes} in Appendix~\ref{app:extensions}).

For the Church numerals the witness grammar has a concrete description. A
\emph{partial numeral} is generated by
\[
  t \;::=\; \bot \;\mid\; \top \;\mid\; \lambda h, x.\,x \;\mid\;
    \lambda h, x.\,h\,(t\,h\,x) \;\mid\; t\sqcup t .
\]

\begin{corollary}[Church data correctness]\label{thm:church}
Let $\tau=(\alpha\to\alpha)\to\alpha\to\alpha$. Then $f : \forall\alpha.\,\tau$
if and only if every context that succeeds on $f$ succeeds on some partial
numeral $t\obsle f$.
\end{corollary}

Joins beneath a successor are needed: the inhabitant
$\lambda h, x.\,h\,(x\sqcup h\,\bot)$ is not $\top$, and some context that
succeeds on it succeeds on no finite join of $\sqcup$-free partial numerals. Corollary~\ref{thm:church} is the analogue in $\D$ of Plotkin's
theorem that the iterators are exactly the elements of functionality
$(A\to A)\to(A\to A)$ for all partial equivalence
relations~\cite[Thm.~7.4]{scott1976data}. Here the type is a single closure,
and its inhabitants include partial and ambiguous numerals and $\top$ as well
as the standard numerals.

\section{Types as closures and the universe \texorpdfstring{$\V$}{V}}\label{sec:closures}

In Scott's lattice $P\omega$, the closures are the fixed points of a definable
universal closure
\begin{equation}\label{eq:V}
  \V \;=\; \lambda a, x.\ \Y\,(\lambda y.\ x \sqcup a\,y),
\end{equation}
and $\V\,a$ is the least closure above $a$~\cite[Thm.~5.5]{scott1976data}.
The same definition works verbatim in $\D$: $a$ is a closure iff $\V\,a = a$.
In particular $\Div = \V\,\K$ \eqref{eq:div} and $\V\,T_\sigma = T_\sigma$
(Theorem~\ref{thm:poly}). Table~\ref{tab:then} summarizes the passage from
Scott's semantic $P\omega$ to the syntactic quotient $\D$, where types are
closed terms, $(\eta)$ holds, and $\A$ replaces primitive integers as the
source of basic types.

Besides the arrow \eqref{eq:arrow}, closures are closed under intersection,
\begin{equation}\label{eq:P}
  P\,a\,d \;=\; \V\,(a\sqcup d), \qquad
  x : P\,a\,d \iff a\,x\obsle x \text{ and } d\,x\obsle x,
\end{equation}
for arbitrary $a$ and $d$; and they are closed under recursion. Scott shows
that $\Y\,F$ is a closure whenever $F$ maps closures to
closures~\cite[Thm.~5.6]{scott1976data}. We take instead
\begin{equation}\label{eq:mu}
  \mu_\V F \;=\; \Y\,(\V\circ F),
\end{equation}
which needs no hypothesis on $F$: it is the least closure $c$ with
$F\,c\obsle c$. Because types are ordinary terms, recursive type binding needs
no separate syntax, only $\lambda$-abstraction; writing $\mu_\V X.\,T$ for
$\mu_\V\,(\lambda X.\,T)$, we have $\Y\,\I=\bot$ (not a closure), whereas
$\mu_\V X.\,X = \I$.

\begin{table}[t]
\centering\small
\begin{tabular}{@{}lll@{}}
\toprule
 & Scott 1976 & This paper \\
\midrule
Domain & $P\omega$, a model & $\D$, the closed terms modulo $\mathcal{H}^*$ \\
Elements & all sets of integers & definable behaviors only \\
Rule $(\eta)$ & fails & holds \\
Primitives & $0$, $x{+}1$, $x{-}1$, conditional & $\Sc$, $\K$, $\J$ \\
A type & a retract or closure & a closure \\
Type of types & $\V$ & $\V$ \\
Basic types & from integer tags, case by case & $\A\,g_\sigma$, uniformly in $\sigma$ \\
Join of two values & raised to $\top$ & kept (polynomial) or raised to $\top$ (exact) \\
Recursive types & $\Y\,F$, if $F$ preserves closures & $\Y\,(\V\circ F)$, always \\
Reasoning & proof theory sketched, after LCF & three Horn clauses (checked in Lean) \\
\bottomrule
\end{tabular}
\caption{Comparison with Scott~\cite{scott1976data}.}
\label{tab:then}
\end{table}

\paragraph{Exact types.}
Ambiguous values can be excluded by intersection \eqref{eq:P}. For a signature
$\sigma$ of $m$ constructors, a \emph{disambiguator} $d_\sigma$ projects and
rebuilds each constructor from its fields: for $m=1$ (such as $\ty{Prod}$,
where $d_{(2)} = \lambda p.\,\pair{p\,\K}{p\,\Fc}$), it collapses joins of
pairs into a single pair and lifts $\bot$ to $\pair{\bot}{\bot}$; for $m\ge 2$,
it dispatches on the input, rebuilding the matched constructor while raising
$\top$ if any other constructor branch also fires.

\begin{theorem}[Exact types]\label{thm:exact}
For every finite signature $\sigma$ there is a finite disambiguator
$d_\sigma$, defined uniformly in $\sigma$, such that the inhabitants of
$P\,T_\sigma\,d_\sigma$ are exactly $\top$, the constructor terms
$c_i\,x_1\dots x_{n_i}$ with arbitrary fields $x_j\in\D$, and $\bot$ if
$\sigma$ has at least two constructors.
\end{theorem}

These are the types of the lower half of Table~\ref{tab:types}, and Scott's
types are of this kind. Unlike the additive polynomial types $T_\sigma$ (which
all contain $\bot$), a single-constructor exact type lifts $\bot$ to its unique
constructor applied to $\bot$ ($\I$ in $\ty{Unit}$ and $\pair{\bot}{\bot}$ in
$\ty{Prod}$), while the empty signature $()$ collapses to $\{\top\}$. Exactness
is incompatible with additivity. In $\amb{Prod}$, the join
$\pair{\K}{\bot}\sqcup\pair{\Fc}{\bot}$ of two pairs is an inhabitant and lies
strictly below the pair $\pair{\J}{\bot}$ (separated by
$\lambda b, y.\,\ty{Bool}\,b$); $\ty{Prod}$ identifies the two, and therefore
does not preserve joins. Both kinds of type are available, and the choice
between them depends on the application.

\begin{table}[t]
\centering\small
\begin{tabular}{@{}lll@{}}
\toprule
\multicolumn{3}{@{}l}{\emph{Polynomial types} $T_\sigma = \A\,g_\sigma$: closures preserving joins} \\
Type & $\sigma$ & Inhabitants \\
\midrule
$\Div$ & $()$ & $\bot,\ \top$ \\
$\ty{Semi}$ & $(0)$ & $\bot,\ \I,\ \top$ \\
$\amb{Bool}$ & $(0,0)$ & $\bot,\ \K,\ \Fc,\ \J,\ \top$ \\
$\amb{Maybe}$ & $(0,1)$ & $\bot,\ \top,\ \mathrm{none},\ \mathrm{some}\,x$, and suprema of joins \\
$\amb{Sum}$ & $(1,1)$ & $\bot,\ \top,\ \mathrm{inl}\,x,\ \mathrm{inr}\,y$, and suprema of joins \\
$\amb{Prod}$ & $(2)$ & $\bot,\ \top,\ \pair{x}{y}$, and suprema of joins \\
\midrule
\multicolumn{3}{@{}l}{\emph{Exact types} $P\,T_\sigma\,d$: one constructor to a value} \\
Type & Definition & Inhabitants \\
\midrule
$\ty{Void}$ & $\top = P\,\Div\,\top$ & $\top$ \\
$\ty{Unit}$ & $\lambda x.\,\I\sqcup\ty{Semi}\,x$ & $\I,\ \top$ \\
$\ty{Bool}$ & $P\,\amb{Bool}\,d$ & $\bot,\ \K,\ \Fc,\ \top$ \\
$\ty{Maybe}$ & $P\,\amb{Maybe}\,d$ & $\bot,\ \mathrm{none},\ \mathrm{some}\,x,\ \top$ \\
$\ty{Sum}$ & $P\,\amb{Sum}\,d$ & $\bot,\ \mathrm{inl}\,x,\ \mathrm{inr}\,y,\ \top$ \\
$\ty{Prod}$ & $P\,\amb{Prod}\,d$ & $\pair{x}{y},\ \top$ \quad (least element $\pair{\bot}{\bot}$) \\
\bottomrule
\end{tabular}
\caption{The basic types. Here $\Fc=\K\,\I$, $\J=\K\sqcup\Fc$,
$\mathrm{none}=\K$, and $x,y$ range over all of $\D$. Each $d$ is the finite
disambiguator of Theorem~\ref{thm:exact} for its signature. Scott's
$\mathbf{boool}$ and sum~\cite{scott1976data} are of the exact kind.}
\label{tab:types}
\end{table}

\begin{example}[Negation]\label{ex:not}
Let $\mathrm{not}_0 = \lambda b.\,b\,\Fc\,\K$, an untyped program, and let
$\mathrm{not} = (\ty{Bool}\to\ty{Bool})\,\mathrm{not}_0$, so that
$\mathrm{not}\,x = \ty{Bool}\,(\ty{Bool}\,x\,\Fc\,\K)$ by \eqref{eq:arrow}.
Then $\mathrm{not}:\ty{Bool}\to\ty{Bool}$ because the arrow is a closure,
and since $\ty{Bool}\,x$ is always one of $\bot,\K,\Fc,\top$, a computation
by cases gives
\[
  \mathrm{not}\,\K = \Fc,\qquad \mathrm{not}\,\Fc = \K,\qquad
  \mathrm{not}\,\J = \top,\qquad
  \mathrm{not}\circ\mathrm{not} \;=\; \ty{Bool}.
\]
The last equation says that double negation acts as the identity on
$\ty{Bool}$, since a closure is the identity on its inhabitants. With
$\amb{Bool}$ in place of $\ty{Bool}$ the same definition gives
$\mathrm{not}\,\J = \J$: the ambiguous boolean is negated branchwise,
whereas the exact type sends it to $\top$.
\end{example}

\paragraph{Parallel-or.}
The exact booleans answer the question of Section~\ref{sec:por}. Write
$\mathrm{B}_2=\ty{Bool}\to\ty{Bool}\to\ty{Bool}$.

\begin{theorem}[The OR table]\label{thm:or}
An inhabitant of $\mathrm{B}_2$ is determined by its values on
$\bot,\K,\Fc,\top$. Exactly ten such tables extend OR, and each is realized by
a closed term. The cast $\mathrm{B}_2\,\mathrm{por}$ of \eqref{eq:por} is the
greatest of them, and it lies above every $f\in\D$ that computes OR on $\K$
and $\Fc$, whether or not $f$ is an inhabitant of $\mathrm{B}_2$.
\end{theorem}

Of the $81$ monotone tables extending OR, the other $71$ are ruled out by how
$\top = \Y\,\K$ behaves under evaluation: because any convergent branch
inspects at least one coordinate where two distinguished inputs differ, feeding
$\top$ in that coordinate immediately absorbs the branch and returns $\top$. In
particular $f\,\top\,\top = f\,\top\,\bot\sqcup f\,\bot\,\top$ for every
$f\in\D$; for example, no OR returns $\bot$ at both $(\top,\bot)$ and
$(\bot,\top)$. On $\bot,\K,\Fc$ the ten tables restrict to all four monotone
extensions of OR (strict, left-first, right-first, and parallel).

\paragraph{The type system.}
Combining the polynomial types of Section~\ref{sec:types} with the closure
constructors above yields a full recursive type grammar.

\begin{theorem}[Type codes]\label{thm:grammar}
Every closed code of the grammar
\[
  T \;::=\; X \;\mid\; T\to T \;\mid\; T_\sigma \;\mid\; \mu_\V X.\,T ,
\]
optionally with further atomic closures, compiles to a closed term that is
a closure. If $F$ maps closures to closures then $\mu_\V F = F(\mu_\V F)$;
in particular every recursive code unfolds without an outer $\V$.
\end{theorem}

A constructor's fields are typed by pre-composing its handler with field
closures. For instance, typing the $\mathrm{some}$ field of $\ty{Maybe}$ by a
closure $X$ gives $\ty{Maybe}_X = \lambda v, n, s.\,\ty{Maybe}\,v\,n\,(s\circ
X)$, so $\ty{Maybe}_X\,(\mathrm{some}\,x) = \mathrm{some}\,(X\,x)$. Applying
$\mu_\V$ yields the Scott numerals $\ty{Nat} = \mu_\V X.\,\ty{Maybe}_X$ (whose
inhabitants are $\mathrm{none}$, $\mathrm{some}^n\,\mathrm{none}$, the partial
numerals $\mathrm{some}^n\,\bot$, the infinite numeral $\Y\,\mathrm{some}$, and
$\top$, just as the polymorphic Church numerals of Corollary~\ref{thm:church}
admit partial and infinite numerals plus nested joins) and, from the signature
$(0,2)$, binary trees
$\ty{Tree} = \mu_\V X.\,\lambda v, l, b.\,T_{(0,2)}\,v\,l\,(\lambda x, y.\,b\,(X\,x)\,(X\,y))$.
Because types are ordinary terms, dependent products require no separate
machinery: whenever $a$ is a closure and $b\,x$ is a closure for every $x : a$,
\begin{equation}\label{eq:pi}
  \Pi\,a\,b \;=\; \lambda f, x.\ b\,(a\,x)\,\bigl(f\,(a\,x)\bigr)
\end{equation}
is a closure, and $\Pi\,\V\,b$ quantifies over all
types~\cite{berardi1991retractions,berline1992retractions}
(Appendix~\ref{app:extensions} uses $\Pi\,\V$ to interpret full System~F).

\section{Inhabited types and propositions}\label{sec:inhabited}

Scott's closure framework was largely set aside in proof theory because every
closure is inhabited by $\top$, so types cannot serve as propositions under the
Curry--Howard correspondence. For programming, however, universal inhabitation
by an explicit error value $\top$ is a feature rather than a defect: real
programs routinely allow an abort or error at every type, and $\top$ can lie
inside a structured value without collapsing the rest of it. Universal
inhabitation also makes every cast total: applying a type to any untyped
program yields an inhabitant of that type, so a generator of random terms needs
no typing rules and no rejection step. Untyped data encodings ordinarily leave
``junk'' terms that encode no value; here every cast collapses ill-formed
inputs to $\top$, so junk adds no inhabitant beyond the error itself.

\paragraph{Propositions as tests.}
Rather than forcing types to double as propositions, propositions are
represented by $\ty{Semi}$-valued semipredicates, following the testing logic
of~\cite[\S\S3.9--3.10]{obermeyer2009automated}. A \emph{test} is an
inhabitant of $\ty{Test} = \I\to\ty{Semi}$, that is, a function whose
every value is one of $\bot$, $\I$, and $\top$ \eqref{eq:semicases}. These
are the truth values: $x$ \emph{passes} $t$ when $t\,x=\I$, \emph{fails} it
when $t\,x=\bot$, and $t$ raises an \emph{error} at $x$ when $t\,x=\top$.
Unlike a type, a test may be passed by nothing, as $\lambda x.\,\bot$ is.
On $\ty{Semi}$, applying one truth value to another satisfies $\bot\,y=\bot$,
$\I\,y=y$, and $\top\,y=\top$, giving the connectives
\[
  p\vee q = \lambda x.\ p\,x\sqcup q\,x, \qquad
  p\wedge q = \lambda x.\ p\,x\,(q\,x)\sqcup q\,x\,(p\,x).
\]

\begin{theorem}[Testing logic]\label{thm:tests}
$\ty{Test}$ is a closure, and $p:\ty{Test}$ iff every value $p\,x$ is one of
$\bot$, $\I$, $\top$. If $p$ and $q$ are tests then so are $p\vee q$ and
$p\wedge q$. Pointwise, $\vee$ is the maximum for the order
$\bot<\I<\top$, and $\wedge$ is the maximum for the order $\I<\bot<\top$.
On tests both connectives are commutative, associative and idempotent,
with units $\lambda x.\,\bot$ and $\lambda x.\,\I$, and each distributes
over the other. The test $\lambda x.\,\top$ absorbs both.
\end{theorem}

So a conjunction passes when both conjuncts pass, fails when one fails and
neither raises an error, and raises an error when either does. There is no
negation: no behavior sends $\bot$ to $\I$ and $\I$ to $\bot$, since
application is monotone. A test guards a term by $\lambda x.\,t\,x\,M$,
which is $M$ where $x$ passes, $\bot$ where it fails, and $\top$ on error.

For a closed test $t$, $t\,x\obsle\I$ holds iff $t\,x\,\bot$ diverges, and
$\I\obsle t\,x$ holds iff $t\,x$ converges. Thus the terms passing a fixed test
form the intersection of a recursively enumerable and a co-recursively
enumerable set. Even for a single test, passing need be neither recursively
enumerable nor co-recursively enumerable: $\ty{Semi}$ already witnesses both
failures.

\section{Related work}\label{sec:related}

The pieces of this type system have been in plain sight for fifty to a hundred
years: Sch\"onfinkel's combinators~\cite{schonfinkel1924bausteine}, Hyland and
Wadsworth's $\mathcal{H}^*$~\cite{hyland1976syntactic,wadsworth1976relation},
Scott's types as closures~\cite{scott1976data}, and Plotkin's
parallel-or~\cite{plotkin1977lcf}. In 1976 Scott already had almost the entire
framework ($\V$, function spaces, closures, and definable union), adding
primitive integer tags only because the two-line combinator $\A$ had not yet
been noticed inside the untyped calculus itself. Over the ensuing decades,
several lines of work walked right up to the same structure from different
angles (universal retractions, retraction--section pairs, dynamic sealing, and
local names) and turned away when universal $\top$-inhabitation parted company
with Curry--Howard, or when stronger unit--counit, blame, or sequentiality
requirements hid $\A$.

\paragraph{Types as retractions and closures.}
This paper builds directly on Scott~\cite{scott1976data}, whose LAMBDA obtains
finite exact types from definable union and a doubly strict conditional, and
whose \S7 treats total functions via partial equivalence relations. Here the
same closure framework is carried out purely syntactically in $\D$, with $\A$
replacing primitive integers.

Berline's survey of universal retractions~\cite{berline1992retractions} is
the closest later work. There every complete lattice has a universal
closure, the least fixed point of $z = x\sqcup u\,z$, which is $\V$; and
universal \emph{finitary} projections and retractions are suprema of
compact ones. The finitary retraction and projection models of
polymorphism due to McCracken~\cite{mccracken1979}, Amadio, Bruce and
Longo~\cite{amadio1986finitary}, and Amadio and
Longo~\cite{amadio1986typefree} build a universal object in this way, as a
supremum of compact retractions below its argument. $\A$ belongs to this
family, but is a supremum over \emph{pairs}; it exists in $\D$, where a
universal retraction is not known to exist. Ershov showed
that $P\omega$ has none. Berardi~\cite{berardi1991retractions} obtained one,
modelling Amadio and Longo's $\lambda\beta p$, by passing to stable functions,
which exclude non-sequential operations such as parallel-or and join. Whether
$\D$ has a universal retraction is open. Berline also observes that retraction
models lack \emph{data correctness}: the polymorphic type of the numerals has
inhabitants that are not numerals. In $\D$ the inhabitants other than
$\top$ are determined by partial numerals (Corollary~\ref{thm:church}). Coquand,
Gunter and Winskel~\cite{coquand1989domain} and Poll, Hemerik and ten
Eikelder~\cite{poll1993cpo} give domain-theoretic frameworks for polymorphism
with recursion and subtyping; Amadio and Curien~\cite{amadio1998domains} survey
the field. Types as sets of terms closed under joins and meets also appear in
the filter models of Barendregt, Coppo and
Dezani-Ciancaglini~\cite{barendregt1983filter} and in semantic
subtyping~\cite{frisch2008semantic}. In all of these, types live in a model or
a separate assignment system, whereas here every closure is itself a closed
term.

\paragraph{Pairs: coercions, contracts, gradual types.}
Retraction--section pairs have been rediscovered across coercion calculi,
contracts, and gradual typing, typically under stronger unit--counit laws
shaped by logical or blame-preservation requirements, and with error placed at
the bottom of the order. Table~\ref{tab:conventions} translates the main
conventions into ours, where error is $\top$ and divergence is $\bot$.

\begin{table}[t]
\centering\small
\begin{tabular}{@{}lll@{}}
\toprule
Source & Law in source & Law in our order \\
\midrule
ep-pairs~\cite{newahmed2018graduality} & $p\circ e = \mathrm{id}$, $e\circ p\sqsubseteq\mathrm{id}$ & $r\circ s = \I$, $s\circ r\sqsupseteq\I$ \\
Henglein $\phi$~\cite{henglein1994dynamic} & $tc!;tc? = \iota$ & $r\circ s = \I$ \\
Henglein $\psi$~\cite{henglein1994dynamic} & $tc?;tc! >_\psi \iota$ & $s\circ r\sqsupseteq\I$ \\
Galois connection~\cite{newlicata2020cbn} & unit and counit & $r\circ s\obsle\I$, $s\circ r\sqsupseteq\I$ \\
admissible pairs & --- & $r\circ s\obsle\I$ only \\
generic pair (Section~\ref{sec:reduction}) & --- & $r\circ s = \I$, $s\circ r\sqsupseteq_\nu\I$ \\
\bottomrule
\end{tabular}
\caption{Conventions for pairs, with $r$ the retraction (projection,
check) and $s$ the section (embedding, tag).}
\label{tab:conventions}
\end{table}

Admissibility requires only the counit inequality $r\circ s\obsle\I$, so
Henglein's $\psi$ law fails for $\A$ (since $\A\,\lambda r, s.\,f\,(s\circ r) =
f\,\top$ from Section~\ref{sec:laws}), whereas the opened generic pair of
Section~\ref{sec:reduction} satisfies the full Galois insertion
(Corollary~\ref{cor:galois}). Findler and Blume~\cite{findler2006contracts}
model contracts as pairs of projections, the server and client projections
playing the parts of $r$ and $s$. New and Ahmed~\cite{newahmed2018graduality}
interpret type precision by ep-pairs, the arrow exchanging embedding and
projection on its domain, matching the polarity recursion of
Section~\ref{sec:binding}. New and Licata~\cite{newlicata2020cbn} work
call-by-name with $(\eta)$, as we do, show that function casts must be the
wrapping \eqref{eq:arrow}, and specify casts by universal properties, as our
Horn clauses specify $\A$. Siek and Wadler's
threesomes~\cite{siek2010threesomes} compose casts by meeting intermediate
types; the analogue for closures is the intersection \eqref{eq:P}.

\paragraph{Parametricity, sealing, and fresh names.}
Relational parametricity~\cite{reynolds1983types,wadler1989theorems} underlies
Proposition~\ref{prop:hereditary}, while Theorem~\ref{thm:payload} is proved by
exhibiting attaining pairs on finite inputs. In the polymorphic blame
calculus~\cite{ahmed2011blame}, type application introduces a binder $\nu X$
that moves through $\lambda$ but not into arguments, raising blame when a
sealed value is inspected; $\A$ behaves in the same way, with $\top$ in place
of blame. Neis, Dreyer and Rossberg~\cite{neis2011nonparametric} observe that
generating fresh type names breaks equivalences under sharing, which is the
phenomenon of \eqref{eq:share}. The annihilation law $x^\ast y = \delta_{xy}$
of the geometry of interaction~\cite{girard1995goi,danos1993local} mirrors the
cancellation of matching retraction--section pairs (and raising to $\top$ on
mismatch) in Appendix~\ref{sec:generic}.

The operational semantics of Section~\ref{sec:reduction}
(Appendix~\ref{sec:generic}) combines three known devices: $\A$ generates local
names as in the $\nu$-calculus of Pitts and Stark~\cite{pitts1993new} (where
applicative equivalence likewise falls short of contextual equivalence at
higher types); each pair $(r_i,s_i)$ acts as a dynamic seal in the sense of
Morris~\cite{morris1973protection}, uninspectable without $r_i$ and unforgeable
without $s_i$; and the unwrapping rule reads head normal forms against a fresh
atom as in normalization by evaluation~\cite{berger1991inverse,danvy1996tdpe}
and Lassen and Levy's normal-form bisimulation for
polymorphism~\cite{lassen1999bisimulation,lassen2008typed}. Pierce and
Sumii~\cite{pierce2000relating} translate System~F into an untyped calculus
with sealing by the polarity recursion of \eqref{eq:hereditary} and conjecture
full abstraction, which Devriese, Patrignani and
Piessens~\cite{devriese2018parametricity} refute because the untyped target has
a universal type while System~F has none. Theorem~\ref{thm:generic} is a
statement of a different form: with no typed source language, it compares two
readings of $\A$ within one untyped calculus, the join over all admissible
instances and the run with a fresh wrapper, and these agree exactly.

\paragraph{The calculus and definability.}
The theory $\mathcal{H}^*$ is due to Hyland and
Wadsworth~\cite{hyland1976syntactic,wadsworth1976relation}. Nondeterministic
and concurrent extensions were studied by de'Liguoro and
Piperno~\cite{deliguoro1995nondeterministic} and by Dezani-Ciancaglini,
de'Liguoro and Piperno~\cite{dezani1998filter}, and Boudol represents
parallelism by join in lattice models of the lazy
$\lambda$-calculus~\cite{boudol1994parallel}. Theorem~\ref{thm:main} stands in
the definability tradition of Plotkin~\cite{plotkin1977lcf}: just as a parallel
conditional makes every finite element of PCF's model definable, join makes
$\A$ definable by combining pairs of successive widths and independent checks
at each width (Appendix~\ref{app:plotkin} develops the direct connection to
Plotkin's model and the full-abstraction literature). The author's
dissertation~\cite[\S3.6]{obermeyer2009automated} proposed a more complicated
constructor of polynomial types, without the supremum \eqref{eq:A} and without
the Horn clauses; whether it agrees with $\A$ is open.

Taken together, these results show that a rich, programmable type system was
already present inside untyped combinatory algebra with join, waiting to be
uncovered rather than engineered from outside. Every theorem stated above has
been verified by the kernel of Lean~4 (Appendix~\ref{app:lean}).

\appendix
\renewcommand{\thesection}{\Roman{section}}
\section{Plotkin's model}\label{app:plotkin}

Join closes Plotkin's gap at every simple type. The closures of
Section~\ref{sec:closures} contain $\top$ and Plotkin's standard model does
not, so we compare the two through typed elements that exclude $\top$. Simple types are
$\sigma ::= o \mid \iota \mid \sigma\to\sigma$. Let $\mathcal{P}_o$ be the
flat domain on $\K$ and $\Fc$, let $\mathcal{P}_\iota$ be the flat domain of
closed terms, and let $\mathcal{P}_{a\to b}$ be the continuous functions from
$\mathcal{P}_a$ to $\mathcal{P}_b$. A closed term is represented by its Scott
code,
\[
  \ulcorner\Sc\urcorner = \lambda s, k, j, a.\,s,\quad
  \ulcorner\K\urcorner = \lambda s, k, j, a.\,k,\quad
  \ulcorner\J\urcorner = \lambda s, k, j, a.\,j,\quad
  \ulcorner x\,y\urcorner = \lambda s, k, j, a.\,a\,\ulcorner x\urcorner\,\ulcorner y\urcorner .
\]
A behavior \emph{realizes} a ground value when it is that boolean or code, or
is $\bot$ for the undefined value. It realizes $\varphi\in\mathcal{P}_{a\to b}$
when it sends every realizer of $d$ to a realizer of $\varphi\,d$. The
\emph{logical order} $\preceq_\sigma$ holds at ground type between realizers
of $d\le e$, and $f\preceq_{a\to b} g$ holds when $f\,u\preceq_b g\,v$ for all
$u\preceq_a v$ with $u\preceq_a u$ and $v\preceq_a v$. The \emph{elements} of
$\sigma$ are the behaviors $x$ with $x\preceq_\sigma x$. A finite element of
$\mathcal{P}_\sigma$ is coded by a closed term read as a tree, with
$\K\,p\,q$ for the step function $p\Rightarrow q$ and $\J\,f\,g$ for a
pointwise join.

\begin{theorem}[Plotkin's model in $\D$]\label{thm:plotkin}
For every simple type $\sigma$:
\begin{enumerate}
\item[(i)] The elements of $\sigma$ are exactly the behaviors that realize a
  point of $\mathcal{P}_\sigma$. Each realizes exactly one point, and if
  $x$ and $y$ realize $d$ and $e$ then $x\preceq_\sigma y$ iff $d\le e$.
\item[(ii)] For elements $x,y$ of $\sigma$, $x\preceq_\sigma y$ iff
  $c\,x\obsle c\,y$ for every element $c$ of $\sigma\to o$.
\item[(iii)] Every compact element of $\mathcal{P}_\sigma$ is realized by a
  closed term.
\item[(iv)] An element $d$ of $\mathcal{P}_\sigma$ is realized by a closed
  term iff the codes of the finite elements below $d$ form a recursively
  enumerable set.
\end{enumerate}
\end{theorem}

Parts (ii), (iii) and (iv) are the analogues of Plotkin's Theorem~4.3,
Lemma~4.5 and Theorem~5.1~\cite{plotkin1977lcf}. Plotkin adds parallel conditionals
for the first two and a further constant $\exists$ for the third. Here join is
the only addition. The join over all codes is the recursive term
\[
  \mathrm{each}\,f \;=\; f\,\ulcorner\Sc\urcorner \sqcup f\,\ulcorner\K\urcorner
  \sqcup f\,\ulcorner\J\urcorner \sqcup
  \mathrm{each}\,\bigl(\lambda x.\,\mathrm{each}\,(\lambda y.\,
  f\,(\lambda s, k, j, a.\,a\,x\,y))\bigr),
\]
and Plotkin's $\exists$ is realized by
\begin{equation}\label{eq:exists}
  \exists \;=\; \lambda g.\ \mathrm{each}\,(\lambda c.\,g\,c\,\K\,\bot)
  \,\sqcup\, g\,\bot\,\bot\,\Fc ,
\end{equation}
which returns $\Fc$ if $g\,\bot=\Fc$, returns $\K$ if $g\,c=\K$ for some code
$c$, and is $\bot$ otherwise. Plotkin's ground type is the flat natural
numbers. We use the flat closed terms, so that the enumeration needs no
numerals, and we have not formalized the transfer to Plotkin's exact model. The
theorem concerns the $\top$-free elements. It does not apply to the closures
of Section~\ref{sec:closures}, whose inhabitants stay sequential at $\top$
(Theorem~\ref{thm:or}).

\paragraph{Related work on full abstraction.}
Milner constructed the unique fully abstract model of
PCF~\cite{milner1977fully}, game semantics later gave a syntax-independent
description of it~\cite{abramsky2000full,hyland2000full}, and Loader showed
that observational equivalence is undecidable even for finitary
PCF~\cite{loader2001finitary}. That line of work keeps the sequential language
and changes the model, whereas Theorem~\ref{thm:plotkin} keeps Plotkin's
standard model and changes the language. Longley and
Normann~\cite{longley2015higher} are the standard reference for these models,
and Escard\'o~\cite{escardo2004synthetic} treats the existential as the
overtness of a subspace, which is the role of $\mathrm{each}$ for the flat
codes. The closest prior result is due to
Goubault-Larrecq~\cite{goubault2015angelic}, who proves that PCF with angelic
choice is fully abstract for a Hoare powerdomain semantics with no parallel
primitive, defining parallel-or by the pattern of \eqref{eq:por} in a typed
language with a call-by-value $\mathsf{let}$ and set-valued semantics.
Theorem~\ref{thm:plotkin} instead relates an untyped calculus to Plotkin's
deterministic model and characterizes its computable elements, including
$\exists$. Müller~\cite{muller2008parallel} extends Plotkin's definability
argument to recursive types with a primitive parallel conditional.

\section{Simple-type closure and System F}\label{app:extensions}

\paragraph{Closure at every simple type.}
In Theorem~\ref{thm:payload}, the positivity hypothesis on $\I$ is needed
for finite typed approximants, but not for closure.

\begin{theorem}[Closure at every simple type]\label{thm:alltypes}
Let $\tau$ be a simple type over $\alpha_1,\ldots,\alpha_n$ and $\I$,
with $\I$ at any polarity. Then $\forall\alpha_1\ldots\alpha_n.\,\tau$
is a closure that preserves all finite joins: it is strict and preserves
binary joins.
\end{theorem}

The decoder $D_n$ and the safe tests in
Proposition~\ref{prop:generic}(ii) can be chosen to preserve binary joins,
so every observation of $\A$ is retained by an exact pair whose
retraction preserves joins. At such a pair the instance of $\tau$
preserves joins, because its argument occurs once, under the retraction
of the result atom or under the identity at $\I$. Every trace of the cast
is a trace of one admissible instance, and instances compose, so an
instance applied to the cast lies below the cast. This is idempotence,
and join preservation follows in the same way. Strictness holds because
every admissible retraction is strict: $r\,\bot\obsle r\,(s\,\bot)\obsle\bot$.
No finite repair is needed.

\paragraph{System F by explicit type passing.}
The product \eqref{eq:pi} gives a cast-inserting translation of System~F,
the explicitly typed polymorphic lambda calculus. Translate a type
variable to its corresponding target variable, an arrow by
\eqref{eq:arrow}, and $\forall\alpha.T$ to
$\Pi\,\V\,(\lambda\alpha.\,\den{T})$. Every type denotes a closure
in an environment assigning closures to free type variables, including
when a quantifier appears inside an arrow.

A term variable translates to its target variable. Ordinary application
and type instantiation translate to application, with a translated term
or type as argument, respectively. At either abstraction the compiler
casts the incoming argument at its binder:
\[
  \den{\lambda x:S.M} = \lambda x.\,\den{M}[\den{S}\,x/x],
  \qquad
  \den{\Lambda\alpha.M} = \lambda\alpha.\,\den{M}[\V\,\alpha/\alpha].
\]
Here $\Lambda$ is source type abstraction and brackets denote
capture-avoiding substitution. The compiler eliminates these target
abstractions to finite SKJ terms by bracket abstraction.

\begin{theorem}[Typing soundness]\label{thm:system-f}
For any closure-valued type environment and any term environment
assigning each free term variable an inhabitant of its declared type,
\begin{equation}\label{eq:program}
  \Gamma\vdash M:T \quad\Longrightarrow\quad \den{T}\,\den{M} = \den{M}.
\end{equation}
Here $\Gamma$ is the source context of declared variable types.
\end{theorem}

For a term abstraction with domain $S$, a raw argument $x$ is used only as
$\den{S}\,x$, which is fixed by the domain cast. Casting the whole function
by \eqref{eq:arrow} applies the domain cast again, with the same result by
idempotence. The induction hypothesis for the body therefore removes
the result cast. Type abstraction uses the same argument with $\V$ as the
domain. In the elimination cases, fixedness of the function supplies
fixedness of its result on a fixed argument. For type instantiation,
the denotation of the substituted type equals that of the type body
in the extended environment.

The translation commutes with simultaneous term and type substitution,
and satisfies the term and type $\beta$ and $\eta$ laws in contextual
equality, including for impredicative instantiation.

\section{Reduction with fresh names}\label{sec:generic}

The term $\Afp$ generates concrete pairs of successive widths. The head
machine below reduces $\A$ directly, using one fresh pair of names
for each call to $\A$ it opens.

\paragraph{The extended calculus.}
Add to the terms of Section~\ref{sec:calculus} the constant $\A$
as primitive syntax. Head reduction is call-by-name, as
before, with three additions.

\emph{Opening.} A head application $\A\,f\,\vec N$ is \emph{opened}: a fresh
pair of \emph{names} $(r_i,s_i)$ is allocated, and reduction continues with
$f\,r_i\,s_i\,\vec N$. Nothing
is ever substituted for a name. A $\beta$-step copies an unopened occurrence
of $\A$ as syntax, so the copies are opened independently, whereas the
occurrences of a name inside one opened call refer to one pair. This is
the distinction \eqref{eq:share}.

\emph{Sections.} A section name is inert. The head normal forms are the
terms $\lambda z_1,\dots,z_n.\ h\,N_1\dots N_k$ in which $h$ is a variable, a
section name, or a retraction name with $k=0$. In particular
$s_i\,N_1\dots N_k$ converges for all $N_1,\dots,N_k$.

\emph{Retractions.} To reduce $r_i\,M$, first reduce $M$ with no pending
arguments. If $M$ diverges, so does $r_i\,M$, and $r_i$ distributes over
the join branches of $M$. On a head normal form,
\begin{equation}\label{eq:retract}
  r_i\,(\lambda z_1,\dots,z_n.\ h\,\vec N) \;\to\;
  \begin{cases}
    N_0[\top/\vec z]\sqcup O_1\sqcup\dots\sqcup O_n
      & \text{if } h\,\vec N = s_i\,N_0\,N_1\dots N_n,\\
    \top & \text{otherwise,}
  \end{cases}
\end{equation}
where the \emph{forwarding obligation} of the $j$-th field is
\[
  O_j \;=\; \A\,\lambda r', s'.\ r'\,\bigl(N_j[s'\,\bot/z_j,\ \top/z_l]_{l\neq j}\bigr),
\]
which the machine reduces like any other call to $\A$, with a further fresh
pair. The obligation converges exactly when a finite run exhibits a
defect: the field, with its own variable replaced by the inert
$s'\,\bot$, reaches a head that $r'$ rejects. Since
$O_j = \ty{Semi}\,(\lambda z_j.\,N_j[\top/z_l]_{l\neq j})\,\bot$, by
\eqref{eq:semicases} it is $\bot$ if $N_j\obsle z_j$ for all values of
the $z_l$, and $\top$ otherwise; this order condition is a consequence of
the rule, not a test performed by the machine. Thus $r_i$ accepts an $\eta$-expansion of
a term $s_i\,N_0$ and returns the least value above $N_0$ for all
$\vec z$. It raises to $\top$ a term whose head is a bound variable, the
section of another pair, or a retraction, and a term headed by $s_i$ with
the wrong number of arguments or with a field that does not forward its
variable. The machine takes a $\beta$-step before it inspects an
abstraction that has a pending argument, so that \eqref{eq:retract} is
applied only to abstractions of the operand itself.

Write $P\Downarrow$ when some choice of join branches reduces the closed
term $P$ to a head normal form. For terms $M$ and $N$ of the extended
calculus, which may contain names of pairs already opened, write
$M\obsle_\nu N$ when $C[M]\Downarrow$ implies $C[N]\Downarrow$ for every
context $C$ of the extended calculus that binds their free variables.

\paragraph{Examples.} In $\ty{Semi}\,\I\,x$ the body reduces to
$r\,(s\,x)$ and then to $x$. In $\ty{Semi}\,\K\,x$ it reduces to
$r\,(\K\,(s\,x)) = r\,(\lambda b.\,s\,x)$, which has one abstraction and no
field, and the result is $\top$, in agreement with \eqref{eq:semicases}.
For the numerals of Section~\ref{sec:binding}, the input
$\lambda h, x.\,h\,x$ gives $r\,(s\,(h\,(r\,(s\,x))))$, which reduces to
the head normal form $h\,(r\,(s\,x))$, equal to $h\,x$, and the ill-typed $\lambda h, x.\,x\,x$ gives $r\,(s\,x\,(s\,x))$,
which has a field and no abstraction, and is $\top$. No pair is guessed
in these computations.

\subsection{Adequacy and exact pairs}

\begin{theorem}[Adequacy]\label{thm:generic}
\leavevmode
\begin{enumerate}
\item[(i)] Let $P$ be a closed term built from $\Sc$, $\K$, $\J$ and the
  constant $\A$. Then $P\Downarrow$ if and only if the term obtained from
  $P$ by replacing $\A$ with $\Afp$ converges.
\item[(ii)] The extension is conservative: for closed terms $M$ and $N$
  built from $\Sc$, $\K$ and $\J$, $M\obsle_\nu N$ if and only if
  $M\obsle N$ in $\D$.
\item[(iii)] For every $a\in\D$, each of the following is equivalent to
  (a)--(c) of Theorem~\ref{thm:main}:
  \begin{enumerate}
  \item[(d)] For every list $\vec x$ of closed terms built from
    $\Sc$, $\K$ and $\J$, the behavior $a\,\vec x$ converges if and only
    if $\A\,\vec x\Downarrow$. The list may be empty.
  \item[(d$'$)] A closed term denoting $a$ is equivalent to
    $\A$ in the order $\obsle_\nu$.
  \end{enumerate}
\end{enumerate}
\end{theorem}

In (a), $\emb{a}$ is the union of the sets $\mathrm{tr}\pair{r}{s}$
over all admissible pairs. In (d), membership of a trace is tested by
the head machine. Closed SKJ stacks suffice because every behavior has
a closed SKJ representative.

Write $\top^n$ for a list of $n$ arguments equal to $\top$. The
field-storing section and its decoder are
\[
  P_n = \lambda x, a_1,\ldots,a_n, k.\, k\,x\,a_1\ldots a_n,
  \qquad
  D_n = \lambda u.\, u\,\top^n\,(\lambda x, a_1,\ldots,a_n.\,x).
\]
A test $d$ is safe for width $n$ when $d\,(P_n\,x)=\bot$ for every $x$.
The decoder satisfies $D_n\,(P_n\,x)=x$, so joining it with any finite
list of safe tests gives an exact retraction for $P_n$.

\begin{proposition}\label{prop:generic}
Let $f$ and the arguments $\vec x$ be closed SKJ terms.
\begin{enumerate}
\item[(i)] \emph{Dominance.} If $f\,r'\,s'\,\vec x$ converges for some
  admissible pair $(r',s')$ of $\D$, then $\A\,f\,\vec x\Downarrow$.
\item[(ii)] \emph{Approximation.} If $\A\,f\,\vec x\Downarrow$, then
  $f\,r'\,s'\,\vec x$ converges with $s'=P_n$ and
  $r'=D_n\sqcup d_1\sqcup\cdots\sqcup d_k$ for some width $n$ and
  finitely many safe tests $d_i$.
\end{enumerate}
\end{proposition}

\begin{corollary}\label{cor:exact}
The completed supremum \eqref{eq:A} is already the supremum of the
packed pairs in Proposition~\ref{prop:generic}(ii) over all widths and
finite lists of safe tests. It is therefore also the supremum of all
exact pairs $r\circ s=\I$. The Horn clauses still have the unique solution
$\A$ when the premise of \eqref{horn:pair} is strengthened to $r\circ s=\I$.
\end{corollary}

Each nonempty trace of the admissible-pair supremum consists of a
callback and a finite argument list. Some admissible instance succeeds
on that trace, so dominance gives a generic run and approximation gives
a packed pair that retains it. The width-zero pair with no tests covers
the empty trace. The strengthened inclusion clause therefore gives
$\A\obsle a$, and the proof that $a\obsle\A$ uses \eqref{horn:comp}
and \eqref{horn:nat}.

Description (d) uses fresh names and a head strategy. The retraction
rules apply to the head normal form of the operand during inspection.

\subsection{The generic pair}

The pair opened by the machine is characterized by two properties: the
section is a fresh atom, inert under every context without its
retraction, and the retraction is the greatest left inverse of the
section.

\begin{theorem}[The generic pair]\label{thm:pair}
Let $(r,s)$ and $(r',s')$ be distinct opened pairs. The following hold in
the order $\obsle_\nu$. The terms may contain live names, and all parts
hold at arbitrary ambient variable depth.
\begin{enumerate}
\item[(i)] $r\,(s\,x) = x$ and $r\,(s'\,x) = \top$.
\item[(ii)] $r\,\bot=\bot$ and $r\,(x\sqcup y) = r\,x\sqcup r\,y$.
\item[(iii)] $s\,\top = \top$.
\item[(iv)] $r\,M$ is the greatest lower bound of
  $\{x \mid M\obsle_\nu s\,x\}$.
\end{enumerate}
\end{theorem}

\begin{corollary}[Galois insertion, pointwise]\label{cor:galois}
For terms $M$ and $x$, which may contain names and free variables,
$r\,M\obsle_\nu x$ if and only if $M\obsle_\nu s\,x$. In particular
$r\,(s\,x)=x$ and $M\obsle_\nu s\,(r\,M)$, so that
$\I\obsle_\nu s\circ r$.
\end{corollary}

\begin{proof}
If $M\obsle_\nu s\,x$ then $r\,M\obsle_\nu r\,(s\,x)=x$ by (i). For the
converse, since $s$ is monotone, it suffices that
$M\obsle_\nu s\,(r\,M)$. A closing context can receive $\I$ or
$\lambda x.\,s\,(r\,x)$ as one shared argument and apply it to $M$, so it
suffices that $\I\obsle_\nu\lambda x.\,s\,(r\,x)$, which is proved in
Appendix~\ref{sec:proofs}.
\end{proof}

The clauses \eqref{horn:comp}, \eqref{horn:nat}, and \eqref{horn:pair}
characterize $\A$ as an element of $\D$, and Theorem~\ref{thm:pair}
characterizes the generic pair once opened. Parts (i) and (iv) play the
parts of \eqref{horn:comp} and \eqref{horn:pair}: the composite is the
identity, and the retraction is the greatest one compatible with the
section. The generic pair satisfies stronger laws than the pairs over
which the supremum \eqref{eq:A} is taken, which need not satisfy
$M\obsle s\,(r\,M)$. This is consistent with
$\A\,\lambda r, s.\,f\,(s\circ r) = f\,\top$, because a term $f$ without
the names cannot distinguish $s\circ r$ from $\top$.

The machine need not terminate, since convergence of $\A\,f\,\vec x$ is
$\Sigma^0_1$-complete, and the retraction rule \eqref{eq:retract} is not
an equation between open terms: a bound variable for which a term may
later be substituted must be left alone. Moreover, while applicative
contexts suffice to test $\obsle_\nu$ for terms without names, they are
incomplete for terms with names: $\top$ and $s\,\bot$ converge under the
same argument lists, and are separated by the context $r\,[\,\cdot\,]$.

\section{Proofs}\label{sec:proofs}

Appendix~\ref{app:lean} identifies the Lean declarations for the
arguments below.

\subsection{Exact witnesses and the recursive term}\label{sec:small-a}

\paragraph{From head runs to packed pairs.}
Approximation proceeds by mutual induction on head exposures and finite
forwarding defects in a successful run. Widths leave enough room for all
observed head shifts and distinguish the names that occur in the run.
A rejection probe sends the target section to $\bot$ and takes a
mismatching head to $\top$. For the flat sections $P_n$ it places $\top$
in the mismatching selector slot and applies the arity test $\Div$; the
identity sections below need no arity test. To expose a forwarding
defect in one field, a probe supplies a fresh packed value
$P_m\,\bot$ to the corresponding binder and selects that field with a
recursive discriminator for $P_m\,\bot$. Every probe is safe for its
target section. All probes for one name contribute to a single
retraction, so each occurrence of either component uses the same pair.

Dominance starts with a concrete successful head reduction and proceeds
by induction on its computation length. The induction also bounds the
forwarding obligations. An admissible retraction may inspect multiple
branches of its operand. The replay therefore bounds such an inspection
using the section applied to a join of matching payloads. Admissibility
then selects a successful continuation on one payload with a strictly
shorter reduction. Together, the two directions give the trace coverage
of Corollary~\ref{cor:exact}.

\paragraph{Box pairs.}
Consider the exact box pairs
\[
  \pair{\lambda u.\,u\,\top^n\,\I}{\lambda x, a_1,\ldots,a_n, k.\,k\,x}.
\]
The callback $\lambda r, s.\, r\,(\K\,(s\,\top))\,\bot$
returns $\bot$ on each of these pairs. The $\K$ consumes the first
decoder argument, leaving $\bot$ in the selector slot.
At width one, the same callback succeeds with $P_1$ and an arity test.
Thus the completed supremum of the box pairs is strictly below $\A$.

\paragraph{The recursive term.}
The term \eqref{eq:Afp} is built from one seed pair and one operation on
pairs. The seed is the identity pair $\pair{\I}{\I}$. Widening a pair
$(r,s)$ makes the section store one more argument in its payload. After
$n$ widenings,
\[
  s_n\,x\,y_1\ldots y_n = \pair{\ldots\pair{\pair{x}{y_1}}{y_2}\ldots}{y_n},
\]
so a selector receives the inner pair and the last field.
Since $\pair{p}{y}\,\K=p$ and $\pair{p}{y}\,(\K\,d)=d\,y$, the widened
retraction has two parts. The first puts $\top$ in the new field, decodes
with $r$, and removes that field with $\K$. The second takes a fresh pair
$(r',s')$ from $a$, puts $s'\,\bot$ in the new field, and applies $r'$ to
that field. On a section value it returns $r'\,(s'\,\bot)$. Inner
widenings test the other fields. The width-$n$ retraction $r_n$ therefore
contains the decoder $\lambda u.\,u\,\top^n\,\K^n$ and, for each field $i$
and each pair $\pair{r'}{s'}\obsle a$, the forwarding test
\[
  \lambda u.\ u\,\top^{i-1}\,(s'\,\bot)\,\top^{n-i}\,\K^{n-i}\,(\K\,r')\,\K^{i-1}.
\]

\paragraph{Equality with the supremum.}
For soundness, suppose $\emb{a}\obsle\A$ and $(r,s)$ is admissible. The
widened pair is admissible, since
\[
  r^+\,(s^+\,x) \obsle \pair{x}{\top}\,\K \sqcup
    a\,(\lambda r', s'.\ \pair{x}{s'\,\bot}\,(\K\,r'))
  = x \sqcup a\,(\lambda r', s'.\ r'\,(s'\,\bot)) = x,
\]
where the last step uses the head rule for $a$. The seed pair is
admissible, so induction on finite unfoldings gives $\emb{\Afp}\obsle\A$.

For completeness, the approximation above uses a section only through
four properties: $\bot$ and $\top$ in its selector slot are absorbing,
a fixed stack after the fields reads the payload, a fixed stack applies a
discriminator to one field, and some safe test rejects a head whose
selector lies beyond the width. The sections $s_n$ have these
properties for $n\ge 1$, with the stacks $\K^n$ and
$\K^{n-i}\,(\K\,d)\,\K^{i-1}$. The replay uses only positive widths, and
all of them lie within a factor of two. A rejection probe at width $n$
needs no arity test. If the mismatching head has a narrower selector,
the decoder puts $\top$ in that slot. If it has a wider one, a field
probe whose discriminator is the decoder $d$ of a positive width puts
$\K\,d$ in the selector slot and $\K$ just before it, so the head returns
$d\,\K=\top$. This probe is safe, since $d\,(s_m\,\bot)=\bot$. The same
decoder may discriminate a forwarding defect. With these probes,
Corollary~\ref{cor:exact} holds with $s_n$ in place of $P_n$. Let
$a=\Afp$. Each width instance $\pair{r_n}{s_n}$ lies below $a$ by
the fixed point equation. Induct on the probes. In a field probe the
pair $\pair{r_m}{s_m}\obsle a$ supplies the marker, its retraction bounds
the discriminator, and the remaining fields are bounded by $\top$. Thus
$r_n$ bounds the decoder and every test in the witness at width $n$.
Trace coverage then places $\A$ below the join of the width instances,
which proves Corollary~\ref{cor:basis} and $\A\obsle\emb{\Afp}$.

\subsection{Closed programs and contextual comparison}

For a single call $\A\,f\,\vec x$ with a closed SKJ callback and arguments,
Theorem~\ref{thm:generic}(i) follows from
Proposition~\ref{prop:generic} and the head rule \eqref{eq:head}.
For nested and higher-order uses of $\A$, the concrete-to-generic
argument first covers the observation by finitely many pair choices and
then carries their assignment through the head computation. Each
opened name keeps its own shared pair. In the other direction, the
finite witnesses from the run are admissible instances of $\A$.

\emph{The open unit.} To prove $\I\obsle_\nu\lambda x.\,s\,(r\,x)$,
mark the occurrences of $\I$ in a closing program and follow a successful
run of the program, replacing each marked $\I$ by $\lambda x.\,s\,(r\,x)$
in a second, target program. The induction is on the source run, with
three conclusions according to where a step occurs. At the top level the
target run is constructed step by step: a marked call becomes the head
normal form $s\,(r\,y)\,\vec N$, which converges at once. Inside the
operand of a retraction $q$ the conclusion is a comparison of readbacks,
$F[\,h\,]\obsle_\nu F[\,N\,]$, where $N$ is the target term, $h$ is the
head that the source exposes, and $F$ is the stack of enclosing
inspections $q\,(\lambda z_1,\dots,z_k.\,[\cdot])\,\vec N$. Names opened by these inspections
are read back as the variables bound by $F$. Here a marked call needs
$q\,(\lambda\vec z.\,M\,\vec N)\obsle_\nu q\,(\lambda\vec z.\,s\,(r\,M)\,\vec N)$,
which holds for every $q$ because a failed forwarding test raises the
right side to $\top$ and otherwise the fields lie below their binders.
A head that a retraction rejects in the source is transferred by
running its readback, reopened inside $F$, to $\top$. A forwarding defect
in a field is transferred through a fresh test section $s'\,\bot$, whose
retraction converges exactly on fields with a finite defect
(Section~\ref{sec:generic}). Neither step substitutes closed terms for
the bound variables, so the failure of the closed-instance principle
does not arise.

\emph{The order $\obsle_\nu$.} Both arguments extend to terms with
abstraction, join and $\A$, and give $M\obsle_\nu N$ whenever $M$
denotes a behavior below that of $N$ under every assignment of pairs
with $r\circ s=\I$ to the names. Conservativity, the cancellation and
discharge laws, and (d$'$) follow. For
Theorem~\ref{thm:pair}(iv) there are three cases: $M$ diverges; some
head normal form of $M$ is rejected, and then $r\,M=\top$; or every head
normal form is accepted, and then $M\obsle_\nu s\,(r\,M)$. Part (iii) is
proved by a simulation that transfers each successful run on $\top$ to a
run on $s\,\top$: if a retraction recognizes the section, its contents
are $\top$, and the run continues.

\subsection{Horn characterization and leastness}

That $\Afp$ satisfies the clauses follows from the head rule
\eqref{eq:head}. For \eqref{horn:nat},
$g\,(f\,r\,s)\obsle g\,(\A\,f)$ by monotonicity. Clause
\eqref{horn:comp} follows from \eqref{eq:AB}, and \eqref{horn:pair}
follows from the definition of the supremum.

The converse is the harder direction. Let $a$ satisfy the clauses.
Clause \eqref{horn:pair} gives $\A\obsle a$. For $a\obsle\A$:
\begin{enumerate}
\item By \eqref{horn:nat}, $a$ is natural for the product signature and
  is fixed by the raw product cast $T_{(2)}$.
\item The product cast sends any value outside the envelope
  $\pair{\top}{\top}$ to $\top$. Since $a$ is fixed, such a value would
  give $a\,\B=\top$, contradicting \eqref{horn:comp}. Thus
  $a\obsle\pair{\top}{\top}$.
\item The rounding lemma for that closure reduces any bound on its
  inhabitants to bounds on finite joins of genuine pairs
  $\pair{r}{s}\obsle a$. This is the main observational step. It
  proceeds by finite Böhm approximation, and it does \emph{not}
  reconstruct a pair from separately chosen components, which would be
  unsound by \eqref{eq:share}.
\item For each such pair, \eqref{horn:comp} gives
  $r\circ s = \pair{r}{s}\,\B\obsle a\,\B\obsle\I$. So the pair is
  admissible and lies below $\A$.
\end{enumerate}
Note that the leastness of $\A$ is proved using a type defined from $\A$,
and that $T_{(2)}\,\A = \A$.

\subsection{Polynomial types}

The proof of Theorem~\ref{thm:poly} has two parts.

\emph{Rejection.} Erase a value by giving every handler the same constant
answer,
\[
  E_\sigma\,f \;=\; \lambda z.\, f\,(\K^{n_1} z)\dots(\K^{n_m} z).
\]
Erasure conjugates through the generator and yields the exact equation
\begin{equation}\label{eq:erase}
  E_\sigma\,(T_\sigma\,f) \;=\; \ty{Semi}\,(E_\sigma\,f).
\end{equation}
So by \eqref{eq:semicases} the output of the cast is $\bot$, or erases to
$\I$, or is $\top$; and an input with $E_\sigma\,f\not\obsle\I$ is raised to
$\top$. Thus every polynomial type rejects ill-formed inputs by way of
$\ty{Semi}$.

\emph{Rounding.} On the remaining inputs, every finite observation of the
cast is an observation of a finite join of constructor terms below it,
obtained by rounding a finite Böhm approximant to constructor form. On
such joins the cast is the identity, by naturality. Together these give
idempotence and the preservation of joins, without assuming that any
retraction preserves joins.

\subsection{Polymorphic types and Plotkin's model}

The proof of Theorem~\ref{thm:payload} proceeds in three stages. First,
for a simple type $\tau$ over one type variable $\alpha$, on each finite
B\"ohm tree $b$ the join defining $(\forall\alpha.\,\tau)\,b$ is attained
by a single admissible pair, which moreover satisfies $r\,(s\,x) = x$. The
section $s$ wraps a value in a finite stack of probes: distinct markers for
the bound variables, a clock that detects a change in the number of
arguments, and selectors for an environment of markers and for a result
tag. The retraction $r$ checks by finite $\eta$-comparison that arguments
are forwarded to the expected markers, and raises the result to $\top$
otherwise. The repair descends along the expected type at each lambda,
repairs arguments at a variable head, uses $\eta$-expansion to compare the
remaining type with the expected type, and requires binders beyond an
atomic answer to be forwarded in order. The repaired form bounds $b$, so
monotonicity and typed fixedness bound the cast by the repair, while the
ranked pair witnesses the reverse inequality. Composing any further
admissible transport with the attaining pair gives idempotence on finite
trees, and approximating a successful observation through both casts by
one finite tree extends it to arbitrary behaviors.

Second, for $n$ type variables $\alpha_1,\ldots,\alpha_n$, each variable
$\alpha_i$ receives the attaining pair composed with a Scott tag:
$s_i = s\circ\mathrm{inj}_i$ and $r_i = \mathrm{proj}_i\circ r$, where
$\mathrm{inj}_i\,x = \lambda k_1,\dots,k_n.\,k_i\,x$ and
$\mathrm{proj}_i\,y = y\,h_1\dots h_n$ with $h_i=\I$ and $h_j=\top$ for
$j\neq i$. Then $r_i\,(s_i\,x) = x$, and $r_i\,(s_j\,x)=\top$ for
$j\neq i$. Retagging the one-variable repair, with $\top$ for each head
whose result variable differs from the expected one, gives the finite
typed repair, and finite approximation of both branches of a join gives
preservation of binary joins.

Third, for positive payload slots $\I$, the repair has two extra variables:
$P$ replaces the variables free in a payload, and $M$ replaces each
detected misuse at a type whose result is a type variable. With
$P=M=\top$ the repair is typed and bounds the original tree, which gives
the upper bound. By sequentiality at $\top$ the repair at $P=M=\top$ is
the join of the repairs at $(\bot,\top)$ and $(\top,\bot)$. The first is
attained by the tagged ranked pairs above with the identity pair at $\I$,
and the second by feeding $N$ arguments $\top$ through an exact pair $q$,
whose density raises $P$ to $\top$. The Church case
(Corollary~\ref{thm:church}) has a separate finite repair using the
partial numeral grammar.

For Theorem~\ref{thm:plotkin}, realizers $t_d$ and tests $c_d$ of compact
elements are defined together by induction on the type, where $c_d\,x=\I$ if
$x$ realizes a point above $d$ and $c_d\,x=\bot$ if it realizes any other
point. The step $p\Rightarrow q$ is realized by $\lambda x.\,c_p\,x\,t_q$, and
a consistent join by $\J$. A recursive retract onto the flat codes, lifted
through arrows, gives finite projections of $\mathcal{P}_\sigma$, and a
convergent observation uses only one of them, so every element acts
continuously. Each $\mathcal{P}_\sigma$ is coherent, so a total boolean program
$\mathrm{valid}$ decides whether a tree denotes a finite element. If $w$
semidecides the codes below $d$ and $R$ decodes a code to a realizer, then
$\mathrm{each}\,(\lambda c.\,w\,c\,(R\,c))$ realizes $d$. Conversely a realizer
$x$ gives the semidecider $\lambda c.\,\mathrm{valid}\,c\,(\mathrm{test}\,c\,x)\,\bot$.
Partial recursive functions compile to closed terms and convergence is
recursively enumerable by head reduction, so the sets of codes semidecided in
$\D$ are exactly the recursively enumerable ones.

\section{The Lean development}\label{app:lean}

The development is a Lean~4 library with pinned Lean and Mathlib versions,
available at \url{https://github.com/fritzo/hstar-lean}.
Terms have exactly four constructors: $\Sc$, $\K$, $\J$, and application.
There are no added axioms and no placeholder proofs; every theorem below
depends only on \texttt{propext}, \texttt{Classical.choice}, and
\texttt{Quot.sound}, and was replayed with \texttt{lake env leanchecker}.
The table lists the headline declarations corresponding to the statements in
this paper (omitting the prefix \lean{Hstar.Observation} and \lean{Hstar});
the repository contains the complete declaration index. (Some Lean proofs and
comments refer to wrapping and unwrapping as sealing and unsealing.)

\begingroup
\small
\begin{longtable}{@{}ll@{}}
\toprule
Statement & Lean declaration \\
\midrule
\endhead
Proposition~\ref{prop:pure-or} & \lean{BoolTables.no_pure_or_above_both}, \lean{pure_sequential} \\
Remark~\ref{rem:range} & \lean{pure_range_singleton_or_infinite} \\
Semi cases \eqref{eq:semicases} & \lean{Behavior.rawSemi_cases}, \lean{div_rejects_nonstrict} \\
Theorem~\ref{thm:main} & \lean{Behavior.a_tfae}, \lean{Completion.aConstructor_eq_A} \\
Head rule \eqref{eq:head} & \lean{Behavior.aConstructor_head_le_iff} \\
Horn clause independence & \lean{Behavior.ALeastnessExample.composition_clause_independent}, \\
 & \quad \lean{naturality_clause_independent}, \lean{inclusion_clause_independent} \\
Corollary~\ref{cor:basis} & \lean{Behavior.widthPair_admissible}, \lean{A_eq_iSup_widthPair} \\
Equational laws \eqref{eq:const}--\eqref{eq:eta} & \lean{Behavior.aBind_constant}, \lean{aBind_comp}, \lean{aBind_fusion}, \dots \\
Widening \eqref{eq:widen}, sharing \eqref{eq:share} & \lean{Behavior.aConstructor_widen_le}, \lean{aBind_duplicate_strict} \\
Theorem~\ref{thm:poly} & \lean{Polynomial.raw_closure}, \lean{raw_preservesJoin} \\
Theorem~\ref{thm:count} & \lean{Polynomial.raw_nullary_fixed_iff}, \lean{nullaryInhabitants_card} \\
Proposition~\ref{prop:hereditary} & \lean{Hereditary.raw_fixes_typed} \\
Theorem~\ref{thm:payload} & \lean{Hereditary.codeRaw_isClosure}, \lean{codeRaw_preservesJoin}, \\
 & \quad \lean{Hereditary.codeRaw_finite_eq_repair}, \lean{codeRaw_fixed_iff} \\
Corollary~\ref{thm:church} & \lean{ChurchNumeral.raw_fixed_iff_treeCover}, \lean{raw_finiteTree} \\
Theorem~\ref{thm:exact} & \lean{Polynomial.denote_exactTerm}, \lean{exact_fixed_iff} \\
Example~\ref{ex:not} & \lean{Behavior.boolNegation_comp}, \lean{booolNegation_join} \\
Theorem~\ref{thm:grammar} & \lean{TypeConstruction.Code.closedTerm_isClosure}, \\
 & \quad \lean{denote_mu_unfold} \\
Dependent product \eqref{eq:pi} & \lean{TypeConstruction.IsClosure.dependentArrow}, \\
 & \quad \lean{isClosure_forall_closures} \\
Theorem~\ref{thm:or} & \lean{BoolTables.or_classification}, \lean{BoolTables.or_greatest} \\
Theorem~\ref{thm:tests} & \lean{TestingLogic.isClosure_testType}, \lean{isTest_iff}, \\
 & \quad \lean{IsTest.or}, \lean{IsTest.and} \\
Theorem~\ref{thm:plotkin} & \lean{PlotkinFlat.model_embedding}, \lean{full_abstraction}, \\
 & \quad \lean{PlotkinFlat.finite_definability}, \lean{definable_iff_re} \\
Theorem~\ref{thm:alltypes} & \lean{Hereditary.codeRaw_isClosure_all}, \\
 & \quad \lean{codeRaw_preservesJoin_all} \\
Theorem~\ref{thm:system-f} & \lean{SystemF.HasType.sound}, \lean{SystemF.Ty.isClosure_denote} \\
Theorem~\ref{thm:generic} & \lean{GenericABind.closed_adequacy}, \lean{code_order_iff}, \\
 & \quad \lean{a_tfae_operational} \\
Proposition~\ref{prop:generic} & \lean{GenericABind.dominance}, \\
 & \quad \lean{callback_planned_approximation} \\
Corollary~\ref{cor:exact} & \lean{Completion.A_eq_sSup_exactPairs}, \lean{A_eq_sSup_safePairs} \\
Theorem~\ref{thm:pair}(i)--(iv) & \lean{GenericABind.contextual_cancellation}, \\
 & \quad \lean{contextual_section_top}, \lean{retraction_infimum_open} \\
Corollary~\ref{cor:galois} & \lean{GenericABind.contextual_retraction_adjunction_open}, \\
 & \quad \lean{contextual_open_unit} \\
\bottomrule
\end{longtable}
\endgroup

\bibliographystyle{plain}
\bibliography{references}

\end{document}